\documentclass[11pt,a4paper]{article}

\usepackage{epsf,epsfig,amsfonts,amsgen,amsmath,amstext,amsbsy,amsopn,amsthm}
\usepackage{amsmath,times,mathptmx}
\usepackage{amsfonts,amsthm,amssymb}
\usepackage{amsfonts}
\usepackage{graphics}
\usepackage{latexsym,bm}
\usepackage{amsfonts,amsthm,amssymb,bbding}
\usepackage{indentfirst}
\usepackage{graphicx}
\usepackage{color}
\usepackage[colorlinks=true,anchorcolor=blue,filecolor=blue,linkcolor=blue,urlcolor=blue,citecolor=blue]{hyperref}
\usepackage{float}
\usepackage{tikz}
\usepackage{amsmath}
\usepackage{bm}
\usepackage{subcaption}
\usepackage{float}

\tikzset{
	paper vertex/.style={
		circle,draw=black,fill=black,inner sep=1.65pt
	},
	paper root/.style={
		circle,draw=black,fill=black,inner sep=2.1pt
	},
	paper edge/.style={
		draw=black,line width=.55pt
	},
	paper join/.style={
		draw=black,line width=3pt
	},
	paper group/.style={
		draw=black!65,line width=.55pt,densely dashed
	},
	paper clique/.style={
		paper group,fill=black!3
	}
}

\evensidemargin=\oddsidemargin\topmargin=-1.5cm

\newtheorem{theorem}{Theorem}[section]
\newtheorem{problem}{Problem}[section]

\newtheorem{lemma}{Lemma}[section]

\newtheorem{definition}{Definition}[section]

\addtocounter{section}{0}

\begin{document}
\title{A Brualdi--Hoffman--Tur\'an problem for cycles under chromatic constraints.
\footnote{Supported by the National Natural Science Foundation of China (No. 12471331).}}

\author{{\bf Benju Wang$^{a,b}$},
 {\bf Jinlong Shu$^{c}$}\thanks{Corresponding author. E-mail address: jlshu@shnu.edu.cn (J. Shu)}
\\
\small $^{a}$ School of Mathematics and Science, Shanghai Normal University, Shanghai 200234, China\\
\small $^{b}$ School of Mathematics and Finance, Chuzhou University, Chuzhou, Anhui 239012, China\\
\small $^{c}$ School of Finance and Business, Shanghai Normal University, Shanghai 200234, China}

\date{}
\maketitle
{\flushleft\large\bf
	 \centerline{Abstract}}	 

Erd\H{o}s (1971) asked for the maximum number of edges in an
$n$-vertex triangle-free graph with chromatic number at least $r$.
Simonovits (1974) studied the analogous problem for finite families
of forbidden graphs. Motivated by these questions, we study the
Brualdi--Hoffman--Tur\'an problem for $m$-edge $C_\ell$-free graphs
under chromatic constraints. For each fixed $\ell\ge5$ and all
sufficiently large $m$, we recover the unrestricted extremal graphs
determined by Zhai, Lin and Shu (2021) and Min, Lou and Huang (2022)
for $\ell=5,6$, and by Li, Zhai and Shu (2024) and Liu, Li, Li and
Yu (2026) for $\ell\ge7$. These graphs have chromatic number $k+1$,
where $k=\lfloor(\ell-1)/2\rfloor$.

For each fixed $\ell\ge5$ and all sufficiently large $m$, we
determine the maximum adjacency spectral radius under the lower
bound $\chi(G)\ge\chi$ when $k+2\le\chi\le\ell-1$ and under the
upper bound $\chi(G)\le\chi$ when $3\le\chi\le k+1$. In each case, the
extremal graph is unique up to isolated vertices. It contains a
set $U$ of $k$ vertices such that all but a bounded number of
nonisolated vertices outside $U$ have neighborhood exactly $U$.
Under the lower bound, $U$ induces a clique. Under the upper
bound, it induces a Tur\'an graph with $\chi-1$ parts. Each
extremal graph has chromatic number exactly $\chi$, so these
results also solve the problem for every prescribed chromatic
number $3\le\chi\le\ell-1$.
\begin{flushleft}
\textbf{Keywords:} Spectral radius; Cycles;
Chromatic number; Brualdi--Hoffman--Tur\'an problem.
\end{flushleft}
\noindent
\textbf{AMS Classification:} 05C35

\section{Introduction}

All graphs considered in this paper are finite, simple and
undirected. For a graph $G$, let $V(G)$ and $E(G)$ denote
its vertex set and edge set, respectively, and write
$n=|V(G)|$ and $m=e(G)=|E(G)|$.
Let $A(G)$ be the adjacency matrix of $G$, with $\rho(G)$ its spectral radius. The chromatic number $\chi(G)$ is the minimum number of colors needed for a proper vertex coloring of $G$. In extremal problems with a prescribed
number of edges, we exclude isolated vertices.
A graph is called $F$-free if it contains no subgraph
isomorphic to $F$. 
The Tur\'an number $\operatorname{ex}(n,F)$ denotes the maximum number of edges in an $n$-vertex $F$-free graph.  

Let \(T_{n,r}\) denote the Tur\'an graph on $n$ vertices, that is, the complete $r$-partite graph whose part sizes differ by at most one. Tur\'an~\cite{Turan41} proved that \(\operatorname{ex}(n,K_{r+1})=e(T_{n,r})\), and \(T_{n,r}\) is the unique extremal graph.
For each graph $F$ with $\chi(F)=r+1\ge3$,
	the Erd\H{o}s--Stone--Simonovits theorem~\cite{ES66,ES46} gives
	$\operatorname{ex}(n,F)=(1-\frac{1}{r}+o(1))\frac{n^2}{2}$ for sufficiently large $n$.
Cycles constitute a fundamental family of forbidden subgraphs.
Let $C_\ell$ denote the cycle of length
$\ell$. For each fixed odd $\ell\ge5$, Simonovits's
theorem~\cite{Simonovits68} gives
$\operatorname{ex}(n,C_\ell)=\lfloor n^2/4\rfloor$
for sufficiently large $n$, with the balanced complete
bipartite graph as the unique extremal graph.
F\"uredi and Gunderson~\cite{FG15} obtained this
characterization for every $n\ge2\ell-2$.
For each fixed even $\ell\ge4$, Bondy and Simonovits~\cite{BS74}
proved that $\operatorname{ex}(n,C_\ell)=O_\ell(n^{1+2/\ell})$.
More generally, one may forbid a family of cycles
(see, e.g., \cite{AHL02,EG59,FKV16,SV08,YP25}).

In 1971, Erd\H{o}s~\cite{Erdos71} asked for the maximum number of
edges in an $n$-vertex triangle-free graph with $\chi(G)\ge r$.
 He also stated the following result for $r=3$,
obtained jointly with Gallai.

\medskip
\noindent\textbf{Theorem (Erd\H{o}s--Gallai~\cite{Erdos71}).}\enspace
\emph{Let $G$ be an $n$-vertex triangle-free graph with $n\ge5$
	and $\chi(G)\ge3$. Then
	$
	e(G)\le \big\lfloor\frac{(n-1)^2}{4}\big\rfloor+1.
$
	The bound is attained by subdividing an edge of $T_{n-1,2}$.}
\par\medskip

Ren, Wang, Wang and Yang~\cite{RWWY} settled the case $r=4$ for all sufficiently large $n$.
For each odd $\ell\ge5$, Zou, Li and Peng~\cite{ZouLP}
settled the corresponding problem for $C_\ell$-free graphs
with $\chi(G)\ge r$ when $3\le r\le\ell-1$ and $n$ is
sufficiently large.

Simonovits~\cite{Simonovits74} considered a more general class of
Tur\'an-type problems with a finite family of forbidden graphs
and additional chromatic conditions, including $\chi(G)\ge r$.

\begin{problem}\label{prob:chromatic-turan}
	Let $\mathcal F$ be a finite family of graphs and let
	$n\ge1$ and $r\ge2$ be integers. Determine the maximum
	number of edges in an $n$-vertex $\mathcal F$-free graph
	$G$ with $\chi(G)\ge r$.
\end{problem}
For $r=3$ and $\mathcal F=\{C_3,C_5,\ldots,C_{2j+1}\}$,
Caccetta and Jia~\cite{CJ02} determined the maximum number of edges and characterized all extremal graphs.

Problem~\ref{prob:chromatic-turan} motivates a spectral question.
How does a chromatic constraint affect the maximum adjacency
spectral radius and the structure of the extremal graphs among
$m$-edge $\mathcal F$-free graphs? When $\mathcal F=\{F\}$ and
the chromatic number is unrestricted, this is the classical
Brualdi--Hoffman--Tur\'an problem \cite{BH85}. 
\begin{problem}[Brualdi--Hoffman--Tur\'an problem\cite{BH85}]
	\label{prob:bht}
	For a fixed graph $F$ and a given number of edges $m$,
	determine
$\max\{\rho(G):e(G)=m,\ G\text{ is }F\text{-free}\}.$
\end{problem}

The $K_3$-free case goes back to Nosal~\cite{Nosal70},
who proved that every triangle-free graph with $m$ edges
satisfies $\rho(G)\le\sqrt m$. Nikiforov~\cite{N02} proved
that for $r\ge2$, every $K_{r+1}$-free graph $G$ with $m$
edges satisfies $\rho(G)^2\le 2(1-1/r)m$. He characterized
the equality cases in~\cite{N06walks}.
Li, Liu and Zhang~\cite{LLZ} proved an edge-spectral version of the Erd\H{o}s--Stone--Simonovits theorem and established the corresponding stability theorem.

Nikiforov~\cite{N09} proved that every $C_4$-free graph $G$
with $m\ge10$ edges satisfies $\rho(G)\le\sqrt m$, with
equality if and only if $G\cong K_{1,m}$.
For longer cycles, let $S_{k,t}=K_k\vee\overline K_t$
denote the complete split graph with a $k$-vertex clique
and an independent set of size $t$. For integers $k\ge1$
and $m\ge\binom{k}{2}$, define
\[
g_k(m)=\frac{k-1+\sqrt{4m-k^2+1}}{2}.
\]
If $m=\binom{k}{2}+kt$, then $\rho(S_{k,t})=g_k(m)$.
Zhai, Lin and Shu~\cite{ZLS} proved that $\rho(G)\le g_2(m)$
for $C_5$-free graphs with $m\ge8$ and $C_6$-free graphs
with $m\ge22$. In both cases, equality holds if and only if
$m$ is odd and $G\cong S_{2,(m-1)/2}$. For sufficiently large
even $m$, Min, Lou and Huang~\cite{MLH} showed that the unique
extremal graph in both cases is obtained from $S_{2,(m-2)/2}$
by attaching a leaf to a clique vertex.
For each fixed $\ell\ge7$, assume that $m$ is sufficiently
large. Set $k=\lfloor(\ell-1)/2\rfloor$ and 
$m-\binom{k}{2}=kt+s$ with $0\le s<k$.
Li, Zhai and Shu~\cite{LZS} proved that every $m$-edge
$C_\ell$-free graph satisfies $\rho(G)\le g_k(m)$, with
equality if and only if $s=0$ and $G\cong S_{k,t}$.
When $s>0$, Liu, Li, Li and Yu~\cite{LLLY} showed that the
unique extremal graph is obtained from $S_{k,t}$ by adding
a vertex adjacent to exactly $s$ clique vertices.
The same extremal graphs also follow from
Corollary~1.13 of Li, Liu and Zhang~\cite{LLZcritical},
applied to the theta graph $\theta_{1,2,\ell-2}$ obtained
by adding a chord between two vertices at distance two
on $C_\ell$.

For each fixed $\ell\ge5$ and all sufficiently large $m$,
the unrestricted $m$-edge $C_\ell$-free extremal graph has
chromatic number $k+1$, where $k=\lfloor(\ell-1)/2\rfloor$.
Thus either condition $\chi(G)\le k$ or $\chi(G)\ge k+2$
rules out this graph. Zhai and Shu~\cite{ZS22} characterized the extremal graph
among $m$-edge $C_4$-free graphs with $\chi(G)\ge3$ for
sufficiently large $m$. Let $K_{1,m-1}+e$ denote the graph
obtained by adding an edge between two leaves of $K_{1,m-1}$.

\medskip
\noindent\textbf{Theorem (Zhai and Shu~\cite{ZS22}).}\enspace
\emph{Let $G$ be a non-bipartite $C_4$-free graph with
	$m\ge26$ edges.
	Then $\rho(G)\le\rho(K_{1,m-1}+e)<\sqrt m$,
	with equality in the first inequality if and only if
	$G\cong K_{1,m-1}+e$.}
\par\medskip

Thus, for $m\ge26$, imposing $\chi(G)\ge3$ changes the
extremal graph from $K_{1,m}$ to $K_{1,m-1}+e$. The new
extremal graph still has a vertex adjacent to all others,
and the edge between two leaves creates a triangle.
Related spectral extremal results for non-bipartite graphs
with $m$ edges cover the triangle-free case~\cite{LNW21,ZS22,LFP24},
the $\{C_3,C_5\}$-free case~\cite{LP22,SL23,LY24}, and more
general lower bounds on odd girth~\cite{LLH24,LLZ25}.
Lou, Lu and Zhai~\cite{LLZ25} also asked which $m$-edge
$K_{r+1}$-free graphs with $\chi(G)\ge r+1$ maximize the
adjacency spectral radius for $r\ge3$.

For $m$-edge $C_\ell$-free graphs, we ask which features of
the unrestricted extremal graph persist when the chromatic
number is prescribed.

\begin{problem}\label{prob:chromatic-cycles}
Let $\ell\ge4$ and $\chi\ge2$ be fixed integers. For all
sufficiently large integers $m$, determine
	\[
	\max\bigl\{\rho(G): e(G)=m,\ G\text{ is }C_\ell\text{-free},
	\ \chi(G)=\chi\bigr\},
	\]
	whenever this class is nonempty, and characterize all graphs
	attaining the maximum.
\end{problem}
For fixed integers $\ell\ge5$ and $3\le\chi\le\ell-1$, we
solve Problem~\ref{prob:chromatic-cycles} for all sufficiently
large $m$. The case $(\ell,\chi)=(4,3)$ was settled by Zhai
and Shu~\cite{ZS22}. In fact, we prove a stronger result.
Theorem~\ref{thm:high} gives a sharp bound under
$\chi(G)\ge\chi$ when $\chi>k+1$, and Theorem~\ref{thm:low}
gives a sharp bound under $\chi(G)\le\chi$ when $\chi\le k+1$.
In each case, the unique extremal graph has chromatic number
exactly $\chi$.
For $\chi=2$, the standard bipartite bound $\rho(G)\le\sqrt m$
is attained by the star $K_{1,m}$.

In both ranges, the extremal graph has a set $U$ of $k$
vertices such that all but a bounded number of vertices
outside $U$ have neighborhood exactly $U$. The graph induced
by $U$ is a clique when $\chi>k+1$ and a Tur\'an graph with
$\chi-1$ parts when $\chi\le k+1$.

\section{Main results}
We next describe the extremal constructions and state
the main results. For $t\ge2$, let $S_{a,t}+e$ denote the graph obtained by adding an edge between two
vertices of the independent set of $S_{a,t}$.
Let $S_{a,t}\bm{\cdot}K_b$ stand for the graph obtained
by identifying one vertex of $K_b$ with one clique
vertex of $S_{a,t}$.
For fixed $\ell$ and $\chi$ in the stated ranges, both
constructions are well defined for all sufficiently large
integers $m$.

\begin{definition}\label{def:high-family}
	Let $\ell,\chi$ be integers with $\ell\ge4$ and
	$\lfloor(\ell+3)/2\rfloor\le\chi\le\ell-1$.
	Choose integers $t\ge2$ and
	$0\le s<\lfloor(\ell-1)/2\rfloor$ such that
	$m=e(H)+s$, where
	\[
	H=
	\begin{cases}
		S_{\lfloor(\ell-1)/2\rfloor,t}+e,
		&\ell=2\chi-2,\\[2pt]
		S_{\lfloor(\ell-1)/2\rfloor,t}\bm{\cdot} K_\chi,
		&\ell\le2\chi-3.
	\end{cases}
	\]
	If $s=0$, define $H_{\ell,\chi}(m):=H$.
	If $s>0$, let $H_{\ell,\chi}(m)$ be the graph obtained
	from $H$ by adding one vertex adjacent to exactly
	$s$ vertices of the clique of the split graph. When $\ell\le2\chi-3$,
	these neighbors include the common vertex of the two cliques.
\end{definition}

\begin{figure}[htbp]
	\centering
	\tikzset{
		paper vertex/.style={circle,draw=black,fill=black,inner sep=1.65pt},
		paper root/.style={circle,draw=black,fill=black,inner sep=2.1pt},
		paper edge/.style={draw=black,line width=.55pt},
		paper join/.style={draw=black,line width=3pt},
		paper group/.style={draw=black!65,line width=.55pt,densely dashed},
		paper clique/.style={paper group,fill=black!3}
	}
	
\begin{subfigure}[t]{.36\textwidth}
	\centering
	\begin{tikzpicture}[scale=1.05,every node/.style={font=\small}]
		\draw[paper clique] (-1.35,0) ellipse (.6 and .9);
		\draw[paper group] (1.25,0) ellipse (.45 and 1.05);
		
		\coordinate (u1) at (-1.35,.4);
		\coordinate (u2) at (-1.35,-.4);
		\coordinate (z) at (-1.35,1.75);
		
		\draw[paper edge] (u1)--(u2);
		\draw[paper edge] (z)--(u1);
		
		\draw[line width=3pt] (-.75,0)--(.8,0);
		
		\draw[paper edge] (1.25,.72)--(1.25,.36);
		\node[right,font=\scriptsize] at (1.25,.54) {$e$};
		\foreach \y in {.72,.36,0,-.36,-.72}{
			\node[paper vertex] at (1.25,\y) {};
		}
		
		\node[paper vertex] at (u1) {};
		\node[paper vertex] at (u2) {};
		\node[paper vertex,label=above:$z$] at (z) {};
		
		\node at (-.05,-1.45) {$S_{2,5}+e$};
		\path (-2.05,-1.8) rectangle (1.95,2.15);
	\end{tikzpicture}
	\caption{The graph $ H_{6,4}(13)$.}
\end{subfigure}
	\begin{subfigure}[t]{.62\textwidth}
		\centering
		\begin{tikzpicture}[scale=1.05,every node/.style={font=\small}]
			\draw[paper clique] (-1.5,0) ellipse (1.7 and 1.1);
			\draw[paper clique] (1.4,0) ellipse (1.2 and 1.1);
			\draw[paper group] (3.9,0) ellipse (.5 and 1.1);
			
			\coordinate (a) at (.2,0);
			\coordinate (u2) at (1.85,.5);
			\coordinate (u3) at (1.85,-.5);
			\coordinate (v1) at (-.85,.55);
			\coordinate (v2) at (-2.15,.55);
			\coordinate (v3) at (-2.15,-.55);
			\coordinate (v4) at (-.85,-.55);
			\coordinate (z) at (1,2);
			
			\draw[paper join] (2.6,0)--(3.4,0);
			\draw[paper edge] (a)--(u2)--(u3)--cycle;
			\foreach \j in {1,...,4}{
				\draw[paper edge] (a)--(v\j);
			}
			\foreach \i/\j in {1/2,1/3,1/4,2/3,2/4,3/4}{
				\draw[paper edge] (v\i)--(v\j);
			}
			\draw[paper edge] (z)--(a);
			\draw[paper edge] (z)--(u2);
			
			\foreach \y in {-.75,-.25,.25,.75}{
				\node[paper vertex] at (3.9,\y) {};
			}
			\foreach \u in {u2,u3,v1,v2,v3,v4}{
				\node[paper vertex] at (\u) {};
			}
			\node[paper root,label=below:$a$] at (a) {};
			\node[paper vertex,label=above:$z$] at (z) {};
			
			\node at (-1.5,-1.5) {$K_5$};
			\node at (1.4,-1.5) {$K_3$};
			\node at (3.9,-1.5) {$\overline K_4$};
			\path (-3.45,-1.85) rectangle (4.65,2.4);
		\end{tikzpicture}
		\caption{The graph $H_{7,5}(27)$.}
	\end{subfigure}
	
	\caption{Two examples of $ H_{\ell,\chi}(m)$.}
	\label{fig:clique-constructions}
\end{figure}
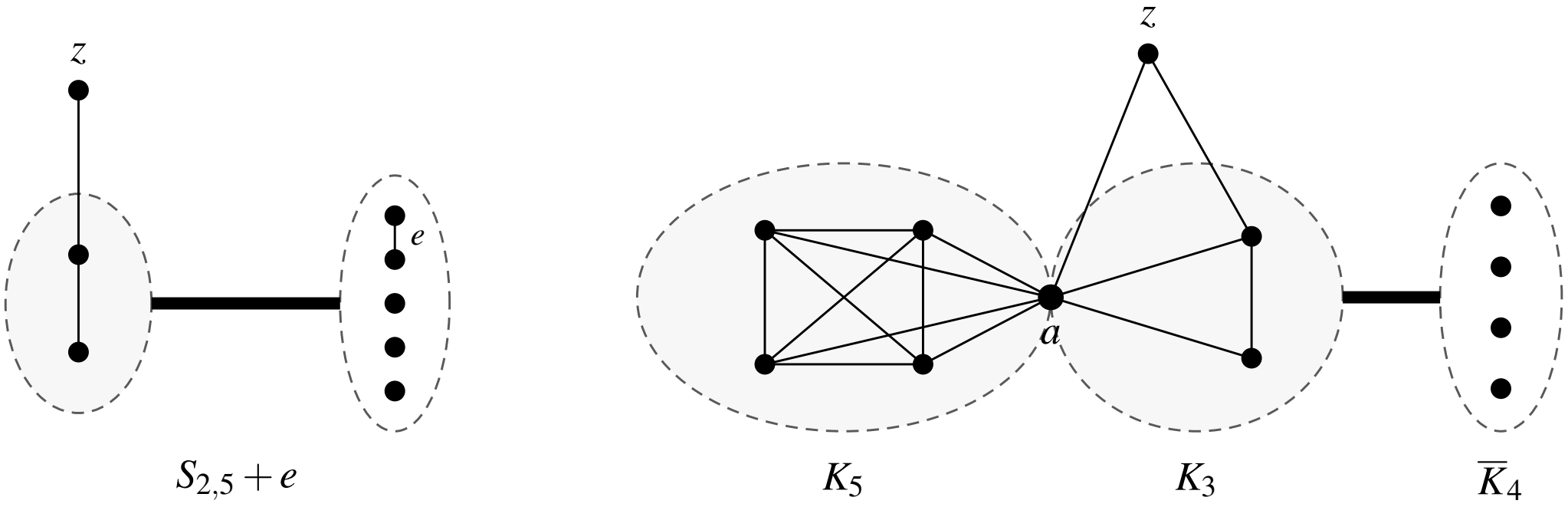

\begin{definition}\label{def:low-family}
	Let $\ell,\chi$ be integers with $\ell\ge5$ and
	$3\le\chi\le\lfloor(\ell+1)/2\rfloor$, and set $T=T_{\lfloor(\ell-1)/2\rfloor,\chi-1}$.
	Choose integers $t\ge0$ and
	$0\le s<\lfloor(\ell-1)/2\rfloor$ such that
	$$
	m-e(T)=\Big\lfloor\frac{\ell-1}{2}\Big\rfloor t+s.$$
	If $s=0$, define
	$T_{\ell,\chi}(m):=T\vee\overline K_t$.
	If $s>0$, let $T_{\ell,\chi}(m)$ be the graph obtained from
	$T\vee\overline K_t$ by adding a vertex $z$ whose neighborhood consists of exactly $s$ vertices of $T$. Vertices from the larger parts are
	selected only after every vertex in the smaller parts has
	been selected. Among parts of equal size, the numbers of
	selected neighbors differ by at most one.
\end{definition}

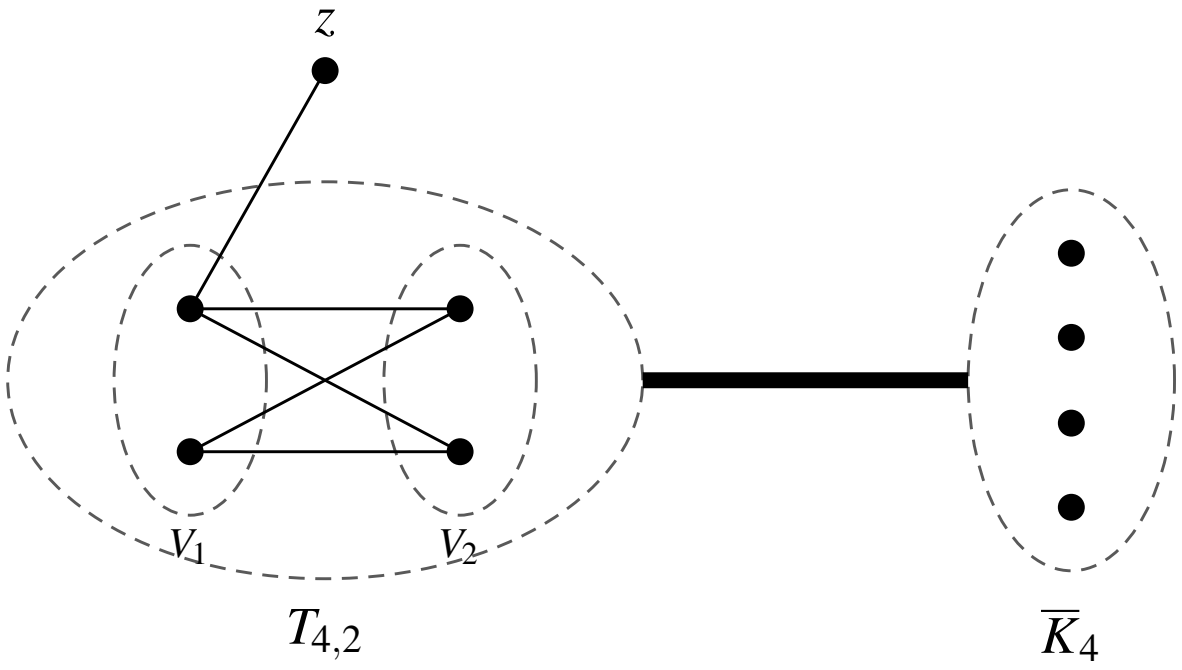
\begin{figure}[H]
	\centering
	\begin{tikzpicture}[scale=1.05,every node/.style={font=\small}]
		\draw[paper group] (-2.5,0) ellipse (2 and 1.25);
		\draw[paper group] (-3.35,0) ellipse (.48 and .85);
		\draw[paper group] (-1.65,0) ellipse (.48 and .85);
		\draw[paper group] (2.2,0) ellipse (.65 and 1.2);
		
		\coordinate (u1) at (-3.35,.45);
		\coordinate (u2) at (-3.35,-.45);
		\coordinate (u3) at (-1.65,.45);
		\coordinate (u4) at (-1.65,-.45);
		\coordinate (z) at (-2.5,1.95);
		
		\foreach \i in {1,2}{
			\foreach \j in {3,4}{
				\draw[paper edge] (u\i)--(u\j);
			}
		}
		\draw[black,line width=3pt] (-.5,0)--(1.55,0);
		\draw[paper edge] (z)--(u1);
		
		\foreach \i in {1,...,4}{
			\node[paper vertex] at (u\i) {};
		}
		\foreach \y in {-.8,-.27,.27,.8}{
			\node[paper vertex] at (2.2,\y) {};
		}
		\node[paper vertex,label=above:$z$] at (z) {};
		
		\node[font=\scriptsize] at (-3.35,-1.05) {$V_1$};
		\node[font=\scriptsize] at (-1.65,-1.05) {$V_2$};
		\node at (-2.5,-1.6) {$T_{4,2}$};
		\node at (2.2,-1.6) {$\overline K_4$};
		\path (-4.7,-1.85) rectangle (3,2.4);
	\end{tikzpicture}
	\caption{The graph $T_{9,3}(21)$.}
	\label{fig:turan-construction}
\end{figure}

Let $h_{\ell,\chi}(m)$ and
$t_{\ell,\chi}(m)$ denote the largest
adjacency eigenvalues of $H_{\ell,\chi}(m)$ and
$T_{\ell,\chi}(m)$, respectively.
The main results of the paper are stated below.
\begin{theorem}\label{thm:high}
	Let $\ell\ge4$ and $\lfloor(\ell+3)/2\rfloor\le\chi\le \ell-1$ be integers.
	There exists $m_0=m_0(\ell,\chi)$ such that, for every $m\ge m_0$,
	every $m$-edge $C_\ell$-free graph $G$ with $\chi(G)\ge\chi$ satisfies
	\[
	\rho(G)\le h_{\ell,\chi}(m).
	\]
	Equality holds if and only if $G\cong H_{\ell,\chi}(m)$.
\end{theorem}

\begin{theorem}\label{thm:low}
	Let $\ell\ge5$ and $3\le\chi\le\lfloor(\ell+1)/2\rfloor$ be integers.
	There exists $m_0=m_0(\ell,\chi)$ such that, for every $m\ge m_0$,
	every $m$-edge $C_\ell$-free graph $G$ with $\chi(G)\le\chi$ satisfies
	\[
	\rho(G)\le t_{\ell,\chi}(m).
	\]
	Equality holds if and only if 
	$G\cong T_{\ell,\chi}(m)$.
\end{theorem}

The two theorems also yield the following result
without chromatic constraints.

\begin{theorem}\label{cor:unrestricted-cycles}
	Let $\ell\ge5$ be fixed.
	For all sufficiently large $m$, every $m$-edge
	$C_\ell$-free graph $G$ without isolated vertices satisfies
	\[
	\rho(G)\le t_{\ell,\lfloor(\ell+1)/2\rfloor}(m).
	\]
	Equality holds if and only if
	$G\cong T_{\ell,\lfloor(\ell+1)/2\rfloor}(m)$.
\end{theorem}

Let $k=\lfloor(\ell-1)/2\rfloor$ and write
$m=\binom{k}{2}+kt+s$, where $0\le s<k$.
Since $\lfloor(\ell+1)/2\rfloor=k+1$, the Tur\'an graph
in this construction is $K_k$. Thus the extremal graph is
$K_k\vee\overline K_t$ when $s=0$. When $s>0$, it is obtained
from $K_k\vee\overline K_t$ by adding one vertex adjacent
to exactly $s$ vertices of $K_k$.

Hence, for sufficiently large $m$, Theorem~\ref{cor:unrestricted-cycles}
recovers the $C_{2k+1}$-free and $C_{2k+2}$-free results of
Li, Zhai and Shu~\cite{LZS}
and Liu, Li, Li and Yu~\cite{LLLY}
for $k\ge3$, including all edge remainders.
For $\ell=5,6$, it also recovers the extremal results of
Zhai, Lin and Shu~\cite{ZLS} for odd $m$
and Min, Lou and Huang~\cite{MLH} for even $m$.
Moreover, the case $(\ell,\chi)=(4,3)$ of
Theorem~\ref{thm:high} recovers the non-bipartite
$C_4$-free result of Zhai and Shu~\cite{ZS22},
whose unique extremal graph is $K_{1,m-1}+e$.

For $\ell\ge5$, we use the stability theorem of Li, Liu and
Zhang~\cite{LLZ} and the dense-core estimates of Fang, Lin and
Zhai~\cite{FLZ} to find a set $U$ of $k$ vertices in each
extremal graph such that all but a bounded number of vertices
outside $U$ have neighborhood exactly $U$. We identify the
subgraph induced by $U$ and then use spectral comparisons to
determine the edges incident with the exceptional vertices.

\section{Preliminaries}
\label{sec:common}
For $u\in V(G)$, let $N_G(u)$ and $d_G(u)$ denote its
neighborhood and degree, respectively. Write $\delta(G)$
for the minimum degree of $G$.
For $X\subseteq V(G)$, set $N_X(u)=N_G(u)\cap X$ and
$d_X(u)=|N_X(u)|$, and let $G[X]$ be the subgraph of $G$
induced by $X$. For any vertex set $X$, write
$G-X=G[V(G)\setminus X]$ and abbreviate $G-\{u\}$ as $G-u$.
For disjoint sets $X,Y\subseteq V(G)$, let $K_{X,Y}$ denote
the complete bipartite graph with parts $X$ and $Y$, and
write $e_G(X,Y)$ for the number of edges of $G$ between
$X$ and $Y$.

In this section, we give some lemmas and tools that we use in our proofs.

\begin{lemma}\label{lem:connected}
	Let $\ell\ge4$, $\chi\ge2$, and $m\ge1$ be integers.
	Among $m$-edge $C_\ell$-free graphs with $\chi(G)\ge\chi$
	(respectively, $\chi(G)\le\chi$), every graph with
	maximum spectral radius is connected.
\end{lemma}

\begin{proof}
	Let $G$ attain maximum spectral radius among graphs satisfying our conditions. 
	Suppose that $G$ is disconnected. Choose a component \(G_1\) such that \(\rho(G_1)=\rho(G)\), and let \(G_2\) be another component. Since $G$ has no isolated vertices, \(G_2\) contains an edge.
	
	Identify one vertex of $G_1$ with one vertex of $G_2$ to form $H$. Let $G'$ denote the graph obtained from $G$ by replacing
	$G_1$ and $G_2$ with $H$. Then
	$e(G')=m$. By relabeling the colors to agree at the	shared vertex, we obtain $\chi(H)=\max\{\chi(G_1),\chi(G_2)\}$
	and
	$\chi(G')=\chi(G).$
	Because $G_1$ and $G_2$ meet at only one vertex, every cycle
	of $H$ lies entirely in one of them. Therefore $G'$ is	$C_\ell$-free.
	The graph $H$ is connected and contains $G_1$ as a proper
	subgraph. By the Perron--Frobenius theorem,
	$
	\rho(G')\ge\rho(H)>\rho(G_1)=\rho(G),
	$
	contradicting the maximality of $\rho(G)$. Hence $G$ is connected.
\end{proof}

\begin{lemma}[\cite{WXH}\label{lem:edge-moving}]
	Let $u,v$ be two vertices of the connected graph $G$.
	Suppose $v_1,v_2,\ldots,v_s$ $(1\le s\le d_G(v))$ are some
	vertices of $N_G(v)\setminus N_G(u)$ and
	$x=(x_1,x_2,\ldots,x_n)^{\top}$ is the Perron vector of $G$,
	where $x_i$ corresponds to the vertex $v_i$ $(1\le i\le n)$.
	Let $G^*$ be the graph obtained from $G$ by deleting the
	edges $(v,v_i)$ and adding the edges $(u,v_i)$
	$(1\le i\le s)$.
	If $x_u\ge x_v$, then $\rho(G)<\rho(G^*)$.
\end{lemma}

We introduce the dense core defined by Fang, Lin and Zhai~\cite{FLZ}. In our proofs, it is used to control the number of deleted edges.

\begin{definition}[\cite{FLZ}]\label{def:dense-core}
	Let $\varepsilon\in(0,\tfrac15)$ be a constant, and define $\Phi(G):=\rho(G)/\sqrt{e(G)}$. A subgraph $G'$ of $G$ with no isolated vertices is called an $\varepsilon$-dense subgraph of $G$ if
	\[
	(1-\varepsilon)e(G)<e(G')<e(G)\quad\text{and}\quad \Phi(G')-\Phi(G)\ge \frac{\varepsilon\big(e(G)-e(G')\big)}{2e(G)}.
	\]
	An $\varepsilon$-core is a graph with no isolated vertices and no $\varepsilon$-dense subgraphs.
\end{definition}

The following estimates for the Perron coordinates of an $\varepsilon$-core will be used to determine its structure.
\begin{lemma}[\label{lem:core-coordinates}\cite{FLZ}]
	Fix $0<\varepsilon<\frac15$. Let $H$ be an $\varepsilon$-core with
	$h$ edges, where $h$ is sufficiently large, and suppose that
	$\rho(H)\ge\sqrt h$. If $\bm{x}$ is a nonnegative unit Perron vector
	of $H$, then
	\begin{enumerate}
		\item[(i)] $x_u x_v>(1-\varepsilon)/(4\sqrt h)$
		for every $uv\in E(H)$.
		\item[(ii)] $2h x_v^2\ge(1-2\varepsilon)d_H(v)$
		whenever $d_H(v)<\varepsilon h$.
	\end{enumerate}
\end{lemma}

For disjoint
sets $U,V\subseteq V(G)$, denote
$d(G,K_{U,V})=|E(G)\mathbin{\triangle}E(K_{U,V})|.$
It counts the missing edges between $U$ and $V$ and the edges of $G$ that do not join $U$ to $V$. We have
\[
d(G,K_{U,V})
=\bigl(|U||V|-e_{G}(U,V)\bigr)+\bigl(e(G)-e_{G}(U,V)\bigr).
\]
Consequently, if $d(G,K_{U,V})=o(e(G))$, then
$|U||V|=e(G)+o(e(G))$. Moreover, only $o(e(G))$ edges are missing between
$U$ and $V$ or lie outside $K_{U,V}$.

We use the following edge-spectral stability theorem
of Li, Liu and Zhang~\cite{LLZ}, stated for $r=2$.

\begin{lemma}[\cite{LLZ}]
	\label{lem:llz-stability}
	Let $F$ be a graph with $\chi(F)=3$.
	For every $\varepsilon>0$, there exist $\delta>0$ and $m_0$
	such that every $F$-free graph $G$ with $m\ge m_0$ edges
	and $\rho(G)^2\ge(1-2\delta)m$ admits disjoint sets
	$U,V\subseteq V(G)$ satisfying
	$
	d(G,K_{U,V})\le\varepsilon m.
	$
\end{lemma}
Let $K_{\ell,\ell,\ell}$ denote the complete tripartite
graph whose three parts each have $\ell$ vertices.
Since $C_\ell$ is $3$-colorable,
$C_\ell\subseteq K_{\ell,\ell,\ell}$.
Thus every $C_\ell$-free graph is
$K_{\ell,\ell,\ell}$-free, so we may apply
Lemma~\ref{lem:llz-stability} with $F=K_{\ell,\ell,\ell}$.
Consequently, for each fixed $\ell\ge4$ and every $\varepsilon>0$,
the following holds for all sufficiently large $m$. Every $m$-edge
$C_\ell$-free graph $G$ with $\rho(G)\ge\sqrt m$ contains disjoint
sets $U,V\subseteq V(G)$ such that $d(G,K_{U,V})\le\varepsilon m$.

When one part has fixed size, the following lemma bounds the spectral radius using the edges inside that part. 

\begin{lemma}[\cite{FLZ} \label{lem:fixed-side}]
	 Let $G$ be a graph with $m$ edges
	and no isolated vertices.  Fix a positive
	integer $a$. If $U,V\subseteq V(G)$ are disjoint such that $|U| = a$ and $d(G,K_{U,V})\le \frac{m}{100|U|}$, then
	\[
	\rho(G)\le\sqrt m+\frac{e(G[U])}{|U|}+O_{a}(m^{-1/2}),
	\]
	for sufficiently large $m$.
\end{lemma}

By~\cite{LZS,ZLS}, for fixed $\ell\ge5$ and all sufficiently
large $m$, every $m$-edge $C_\ell$-free graph $G$ satisfies
\begin{equation}\label{eq:cycle-upper}
	\rho(G)\le \frac{k-1+\sqrt{4m-k^2+1}}{2}
	\le \sqrt m+O_\ell(1).
\end{equation}
We next use \eqref{eq:cycle-upper} to extract an
$\varepsilon$-core while controlling the number of deleted
edges and the spectral radius of the core.
Fix a constant $\varepsilon=\varepsilon(\ell)$ with
$0<\varepsilon<1/(2(\ell+1))$.

\begin{lemma}\label{lem:pruning}
	Fix an integer $\ell\ge5$ and positive constants $c,D>0$.
	Let $G$ be an $m$-edge $C_\ell$-free graph  satisfying
	$\rho(G)\ge\sqrt m+c-D/\sqrt m$.
	For sufficiently large $m$, $G$ contains an
	$\varepsilon$-core $H$ with $h$ edges such that
			$m-h=O_{\ell,c,D}(\sqrt m)$ and
$\rho(H)\ge\sqrt h+c-O_{\ell,c,D}(h^{-1/2}).$
\end{lemma}

\begin{proof}
	Starting with $G_0=G$,  we repeatedly replace the current graph by an $\varepsilon$-dense subgraph whenever such a subgraph exists and
	the current graph has at least $\frac{m}{2}$ edges.
	Since the number of edges strictly decreases at each step,
	this process terminates. Write
	\[
	G=G_0\supset G_1\supset\cdots\supset G_t=H,
	\quad m_i=e(G_i).
	\]
	Thus either $h<\frac{m}{2}$ or $H$ has no $\varepsilon$-dense subgraph.
	We shall exclude the first possibility.
	
	If $t\ge1$, then $m_{t-1}\ge \frac{m}{2}$. Definition~\ref{def:dense-core} gives
	$h>(1-\varepsilon)m_{t-1}\ge(1-\varepsilon)\frac{m}{2}$.
	If $t=0$, then $h=m$. Hence
$\frac{(1-\varepsilon)m}{2}\le h\le m.$	
	For each $0\le i<t$, the definition gives
	\[
	\Phi(G_{i+1})-\Phi(G_i)
	\ge\frac{\varepsilon(m_i-m_{i+1})}{2m_i}
	\ge\frac{\varepsilon(m_i-m_{i+1})}{2m},
	\]
	where the second inequality follows from $m_i\le m$.
	Summing over $i$, we obtain
\begin{equation}\label{eq:H-G}
	\Phi(H)-\Phi(G)
	\ge\frac{\varepsilon}{2m}
	\sum_{i=0}^{t-1}(m_i-m_{i+1})
	=\frac{\varepsilon(m-h)}{2m}.
\end{equation}
	
	Since $H\subseteq G$, the graph $H$ is $C_\ell$-free.
	By \eqref{eq:cycle-upper}, we have
$
	\Phi(H)\le1+O_\ell(m^{-1/2}).
$
Consequently,
	\[
	\frac{\varepsilon(m-h)}{2m}
	\le\Phi(H)-\Phi(G)
	\le O_{\ell,c,D}(m^{-1/2}),
	\]
	and therefore $m-h=O_{\ell,c,D}(\sqrt m)$.
	It follows that $h>\frac{m}{2}$ for sufficiently large $m$.
	
	If $H$ had an $\varepsilon$-dense subgraph, then the replacement process could continue, contrary to termination.
	Thus $H$ has no $\varepsilon$-dense subgraph.
	Every graph in the process has no isolated vertices,
	so $H$ is an $\varepsilon$-core.
	Finally, for sufficiently large $m$, $\Phi(H)\ge\Phi(G)$ implies
	$$
		\rho(H)
		\ge\rho(G)\sqrt{\frac hm}
		\ge\sqrt h+c\sqrt{\frac hm}-D\frac{\sqrt h}{m}
		\ge\sqrt h+c-O_{\ell,c,D}(h^{-1/2}).
$$
This completes the proof.
\end{proof}

Let $H$ be the $\varepsilon$-core obtained in Lemma~\ref{lem:pruning}. Since $H$ is $C_\ell$-free and $\rho(H)>\sqrt h$,
Lemma~\ref{lem:llz-stability} gives disjoint sets
$U,V\subseteq V(H)$ such that $d(H,K_{U,V})=o(h)$.
Interchanging $U$ and $V$ if necessary, assume that
$|U|\le|V|$. 
Then $|U||V|=(1+o(1))h$.
Let $\bm{x}=(x_v)_{v\in V(H)}$ be a nonnegative unit Perron
vector of $H$. Then
$\sum_{v\in V(H)}x_v^2=1$
and
$\rho(H)=2\sum_{uv\in E(H)}x_ux_v.$
Moreover, Lemma~\ref{lem:core-coordinates}(i) gives
$x_ux_v>0$ for every $uv\in E(H)$. Since $H$ has no isolated
vertices, it follows that $x_v>0$ for every $v\in V(H)$.
The triangle inequality and Cauchy--Schwarz inequality give
$$
	\Big|\rho(H)-2\sum_{uv\in E(K_{U,V})}x_ux_v\Big|
	\le 2\sum_{uv\in E(H)\triangle E(K_{U,V})}x_ux_v
	\le \sqrt{2d(H,K_{U,V})}
	= o(\sqrt h).
$$

Since $\rho(H)>\sqrt h$, \eqref{eq:cycle-upper} gives
$\rho(H)/\sqrt h\to1$. Together with $|U||V|=(1+o(1))h$,
this yields 
\[
\frac{2\bigl(\sum_{u\in U}x_u\bigr)
	\bigl(\sum_{v\in V}x_v\bigr)}
{\sqrt{|U||V|}}
=\frac{\rho(H)+o(\sqrt h)}
{\sqrt{|U||V|}}
=1+o(1).
\]

Meanwhile, expanding the squares, we obtain
\begin{equation*}
	\begin{aligned}
0\le&
\sum_{w\notin U\cup V}x_w^2
+\sum_{u\in U}
\Big(x_u-\frac1{|U|}\sum_{w\in U}x_w\Big)^2
+\sum_{v\in V}
\Big(x_v-\frac1{|V|}\sum_{w\in V}x_w\Big)^2\\
&=1-\frac{\bigl(\sum_{u\in U}x_u\bigr)^2}{|U|}
-\frac{\bigl(\sum_{v\in V}x_v\bigr)^2}{|V|}\\
&\le1-\frac{2\bigl(\sum_{u\in U}x_u\bigr)
\bigl(\sum_{v\in V}x_v\bigr)}
{\sqrt{|U||V|}}
=o(1).
	\end{aligned}
\end{equation*}

Since all three sums are nonnegative, we obtain
\begin{equation}\label{eq:mass-flatness}
\sum_{w\notin U\cup V}x_w^2=o(1)
~~\text{and}~~
\sum_{u\in U}
\Big(x_u-\frac1{|U|}\sum_{w\in U}x_w\Big)^2=o(1).
\end{equation}
The second estimate also holds with $U$ replaced by $V$.
Moreover,
$
\Big(
\frac{\sum_{u\in U}x_u}{\sqrt{|U|}}
-\frac{\sum_{v\in V}x_v}{\sqrt{|V|}}
\Big)^2
\le o(1).
$
Consequently,
\begin{equation}\label{eq:mass-sums}
	\frac{1}{\sqrt{|U|}}\sum_{u\in U}x_u=\frac{1}{\sqrt2}+o(1)
	~~\text{and}~~
	\frac{1}{\sqrt{|V|}}\sum_{v\in V}x_v=\frac{1}{\sqrt2}+o(1).
\end{equation}

We retain the notation above and assume that $|U|\le|V|$.

\begin{lemma}\label{lem:small-side}
$|U|\le\lfloor(\ell-1)/2\rfloor$.
\end{lemma}
\begin{proof}
Suppose for contradiction that
$|U|\ge\lfloor(\ell-1)/2\rfloor+1$
for sufficiently large $h$.	The proof is divided into two cases.
	
	\medskip\noindent\emph{Case 1. $\ell$ is even.}
	Let $S$ consist of the $\frac{\ell}{2}$ vertices of $U$
	with the most neighbors in $V$. We have
	\[
	\sum_{u\in U}(|V|-d_V(u))
	=\bigl|E(K_{U,V})\setminus E(H)\bigr|
	\le d(H,K_{U,V})=o(h).
	\]
	Then
	\[
	\sum_{u\in S}(|V|-d_V(u))
	\le\frac{\ell}{2|U|}
	\sum_{u\in U}(|V|-d_V(u))
	=o(|V|),
	\]
	where the last estimate follows from
 $|U||V|=(1+o(1))h$.
	Thus 
	$$
		\Big|\bigcap_{u\in S}N_V(u)\Big|
		=|V|-\Big|\bigcup_{u\in S}\bigl(V\setminus N_V(u)\bigr)\Big|
		\ge |V|-o(|V|).
	$$
	For sufficiently large $h$, this gives a copy of \(K_{{\ell}/{2},{\ell}/{2}}\) in $H$, which contains \(C_\ell\). A contradiction.
	
\medskip
\noindent\emph{Case 2. $\ell$ is odd.}
Write $\ell=2k+1$, so $|V|\ge |U|\ge k+1$.
Let $U_0$ consist of the vertices of $U$ with at most
$\varepsilon|V|$ nonneighbors in $V$, and define $V_0$
symmetrically. Each vertex of $U\setminus U_0$ has more than $\varepsilon|V|$
nonneighbors in $V$. Counting the missing edges gives
\[
\varepsilon|V|\,|U\setminus U_0|
\le |U||V|-e_H(U,V)=o(|U||V|).
\]
Thus $|U\setminus U_0|=o(|U|)$, and similarly
$|V\setminus V_0|=o(|V|)$. Since $|V|\ge |U|\ge k+1$,
we have
$|U_0|\ge k+1$ for sufficiently large $h$. Moreover,
$|V|^2\ge |U||V|=(1+o(1))h$ and $|V_0|=(1-o(1))|V|$. For distinct $u,u'\in U_0$,
\[
|N_{V_0}(u)\cap N_{V_0}(u')|
\ge |V_0|-2\varepsilon|V|
\ge(1-2\varepsilon-o(1))(k+1)
>k.
\]
Thus any two vertices of \(U_0\) have at least $k+1$ common neighbors in \(V_0\). The same estimate holds with $U$ and $V$ interchanged.
Deleting $U\setminus U_0$ and $V\setminus V_0$ from
$K_{U,V}$ changes only $o(h)$ edges, so
$d(H,K_{U_0,V_0})=o(h)$. Let $\bm y$ be the nonnegative
unit Perron vector of $K_{U_0,V_0}$, extended by zero to
$V(H)$. Its entries on $U_0$ and $V_0$ are
$1/\sqrt{2|U_0|}$ and $1/\sqrt{2|V_0|}$, respectively.
Applying \eqref{eq:mass-sums} to $U_0,V_0$ gives
\[
\bm x^\top\bm y
=\frac1{\sqrt2}\Big(
\frac{\sum_{u\in U_0}x_u}{\sqrt{|U_0|}}
+\frac{\sum_{v\in V_0}x_v}{\sqrt{|V_0|}}
\Big)
=1+o(1),
\] and hence
$
\|\bm x-\bm y\|_2^2
=\|\bm x\|_2^2+\|\bm y\|_2^2-2\bm x^\top\bm y
=o(1).
$

 Suppose that some vertex
$z\in V(H)\setminus(U_0\cup V_0)$ has at most one neighbor
in each of $U_0$ and $V_0$. Every edge from $z$ to a vertex outside $U\cup V$ is counted by $d(H,K_{U,V})$. Hence
\[
d_H(z)\le 2+|U\setminus U_0|+|V\setminus V_0|
+d(H,K_{U,V})=o(h).
\]
Since $H$ has no isolated vertices, $0<d_H(z)<\varepsilon h$ for all sufficiently large $h$. Using Lemma~\ref{lem:core-coordinates}(ii) and $\rho(H)>\sqrt h$,
we obtain $\rho(H)x_z\ge  \sqrt{\frac{(1-2\varepsilon) d_H(z)}{2}}$.
On the other hand, the eigenvalue equation at $z$ gives
\[
\begin{aligned}
\rho(H)x_z
=\sum_{w\in N_H(z)}x_w
=\sum_{w\in N_H(z)}y_w
+\sum_{w\in N_H(z)}(x_w-y_w).
\end{aligned}
\]

The first sum is at most $1/\sqrt{2|U_0|}+1/\sqrt{2|V_0|}$,
since $z$ has at most one neighbor in each set. By
Cauchy Schwarz inequality, the second sum is at most
$\sqrt{d_H(z)}\,\|\bm{x}-\bm{y}\|_2$. Since $d_H(z)\ge1$,
we obtain
\[
\begin{aligned}
	\rho(H)x_z
	&\le \Big(
	\frac{1}{\sqrt{2|U_0|}}+\frac{1}{\sqrt{2|V_0|}}
	+\|\bm{x}-\bm{y}\|_2
	\Big)\sqrt{d_H(z)}\\
	&\le \Big(\frac{1}{\sqrt6}+o(1)\Big)\sqrt{d_H(z)}.
\end{aligned}
\]
Since $\varepsilon<\frac{1}{3}$,
this contradicts the lower bound for sufficiently large $h$.
Thus every vertex $z\in V(H)\setminus(U_0\cup V_0)$ has at least two neighbors in at least one of $U_0,V_0$.

Color $V_0$ blue. Color each vertex outside $V_0$ red if it
has at least two neighbors in $V_0$, and blue otherwise.
Thus all vertices of $U_0$ are red. Every red vertex has
at least two neighbors in $V_0$, and every blue vertex has
at least two neighbors in $U_0$.

Every bipartite graph with $h$ edges has spectral radius at
most $\sqrt h$. Since $\rho(H)>\sqrt h$, there must be an edge
$ab$ whose endpoints have the same color. By interchanging
the colors and the roles of $U_0$ and $V_0$ if necessary,
assume that both endpoints are red. Then $a,b\notin V_0$, and each has at least two neighbors in $V_0$. Choose distinct vertices
$q_1\in N_{V_0}(a)$ and $q_k\in N_{V_0}(b)$, and choose
$k-2$ further distinct vertices $q_2,\ldots,q_{k-1}$ in $V_0$.
For $1\le i<k$, choose
$
p_i\in
\bigl(N_{U_0}(q_i)\cap N_{U_0}(q_{i+1})\bigr)
\setminus\{a,b,p_1,\ldots,p_{i-1}\}.
$
This is possible because there are at least $k+1$ common
neighbors and at most $i+1\le k$ vertices are excluded.
The cycle
$
a\,q_1\,p_1\,q_2\,\cdots\,p_{k-1}\,q_k\,b\,a
$
has length $2k+1=\ell$, contradicting the assumption that $H$
is $C_\ell$-free. Hence $|U|\le\lfloor(\ell-1)/2\rfloor$ for
all sufficiently large $h$.
\end{proof}

	\begin{lemma}\label{lem:core-completion}
		Suppose that $|U|=\lfloor(\ell-1)/2\rfloor$
		and $e(H[U])>0$.
		For sufficiently large $h$,
		$N_H(v)=U$ for every $v\in V(H)\setminus U$.
	
	\end{lemma}

\begin{proof}
 Denote
	$W=\bigcap_{u\in U}N_V(u),$
	$Y=V(H)\setminus(U\cup W).$
	By the definition of $W$, each vertex of $V\setminus W$
	is nonadjacent to at least one vertex of $U$. Hence
	\[
	|V\setminus W|
	\le |U||V|-e_{H}(U,V)
	\le d(H,K_{U,V})
	=o(h).
	\]
	Since $|U|$ is fixed and $|U||V|=(1+o(1))h$, we have
	$|V|=\Theta(h)$ and hence $|V\setminus W|=o(|V|)$.
	Moreover, $K_{U,W}\subseteq H$ and
$
	h-|U||W|=h-|U||V|+|U||V\setminus W|=o(h).
$
	By Cauchy--Schwarz inequality and $\sum_{w\in V(H)}x_w^2=1$, we have
	$
	\Big(\frac{1}{|V|}\sum_{w\in V}x_w\Big)^2
	\le \frac{1}{|V|}\sum_{w\in V}x_w^2
	\le \frac{1}{|V|}.
	$
Using $(a+b)^2\le 2a^2+2b^2$ and \eqref{eq:mass-flatness},
we obtain
\[
\sum_{v\in V\setminus W}x_v^2
\le
2\sum_{v\in V}
\Bigl(x_v-\frac1{|V|}\sum_{w\in V}x_w\Bigr)^2
+\frac{2|V\setminus W|}{|V|}
=o(1).
\]
By the definition of $Y$, \eqref{eq:mass-flatness} and the
preceding estimate give
\begin{equation}\label{eq:completion-mass2}
	\sum_{y\in Y}x_y^2
	=\sum_{z\notin U\cup V}x_z^2
	+\sum_{v\in V\setminus W}x_v^2
	=o(1).
\end{equation}

	Fix $v\in V(H)\setminus U$.
	At most $|U|$ edges incident with $v$ belong to
	$K_{U,W}$, so
	\[
	d_H(v)\le |U|+h-|U||W|
	=|U|+o(h)<\varepsilon h.
	\]
Combined with $\rho(H)>\sqrt h$, Lemma~\ref{lem:core-coordinates}(ii) yields
$
\rho(H)x_v
\ge\sqrt{\frac{(1-2\varepsilon)d_H(v)}2}.
$
On the other hand, 
we claim every vertex $v\notin U$ has at most one neighbor in $W$.
Otherwise, choose distinct $w_1,w_2\in N_W(v)$.
Label the vertices of $U$ as $u_1,u_2,\dots,u_{|U|}$ so that
$u_1u_2\in  E(H[U])$.
Since $|W|\to\infty$, choose distinct vertices
$z_1,\ldots,z_{|U|-1}\in W\setminus\{v,w_1,w_2\}$.
Then
$
v\,w_1\,u_1\,z_1\,u_2\,\cdots\,
z_{|U|-1}\,u_{|U|}\,w_2\,v
$
is a $C_{2|U|+2}$.
Replacing $u_1z_1u_2$ by the edge $u_1u_2$
gives a $C_{2|U|+1}$.
Since $|U|=\lfloor(\ell-1)/2\rfloor$, $\ell\in\{2|U|+1,2|U|+2\}$.
This contradicts that $H$ is \(C_\ell\)-free. Thus the eigenvalue equation and
the Cauchy--Schwarz inequality give
\[
\begin{aligned}
	\rho(H)x_v
	&=\sum_{u\in N_H(v)\cap U}x_u
	+\sum_{w\in N_H(v)\cap W}x_w
	+\sum_{z\in N_H(v)\cap Y}x_z\\
	&\le \sqrt{|U|}+1
	+\sqrt{d_H(v)}\Big(\sum_{z\in Y}x_z^2\Big)^{1/2}.
\end{aligned}
\]

Combining these upper and lower bounds yields
\[
\Big(
\sqrt{\frac{1-2\varepsilon}{2}}
-\Big(\sum_{z\in Y}x_z^2\Big)^{1/2}
\Big)\sqrt{d_H(v)}
\le\sqrt{|U|}+1.
\]
By \eqref{eq:completion-mass2}, $d_H(v)=O_\ell(1)$
for sufficiently large $h$  and consequently,
$
x_v
=\frac1{\rho(H)}\sum_{u\in N_H(v)}x_u
\le\frac{\sqrt{d_H(v)}}{\rho(H)}
=O_\ell(h^{-1/2}).
$
	If $vw\in E(H-U)$, then
	$x_vx_w=O_\ell(h^{-1})=o(h^{-1/2})$, contradicting
	Lemma~\ref{lem:core-coordinates}(i).
	Thus $E(H-U)=\varnothing$.
	
Since $H$ has no isolated vertices,
	every $v\in V(H)\setminus U$ satisfies
	$N_H(v)\subseteq U$ and $1\le d_H(v)\le|U|$.
	For every $u\in U$, \eqref{eq:mass-flatness} gives
	$
	\bigl(x_u-\frac1{|U|}\sum_{w\in U}x_w\bigr)^2=o(1).
	$
	Combining this with \eqref{eq:mass-sums}, we obtain
$	x_u
		=\frac1{\sqrt{2|U|}}+o(1).
	$
	By Lemma~\ref{lem:core-coordinates}(ii), we obtain
$$
		(1-2\varepsilon)d_H(v)
		\le 2h x_v^2
		=\frac{2h}{\rho(H)^2}
		\Big(\sum_{u\in N_H(v)}x_u\Big)^2
		=\frac{d_H(v)^2}{|U|}+o(1),
$$
where $\rho(H)=(1+o(1))\sqrt h$.
	Using the choice of
	$\varepsilon$, we obtain $	d_H(v)>|U|-1$
	for sufficiently large $h$.
	It follows that $d_H(v)=|U|$.
	Therefore $N_H(v)=U$ for every $v\notin U$.
\end{proof}

\begin{lemma}\label{lem:core-partition}
Let $\ell\ge5$ and $2\le r\le k$ be integers, where
$k=\lfloor(\ell-1)/2\rfloor$, and fix $D>0$.
	Let $G$ be an $m$-edge $C_\ell$-free graph 
satisfying
	\[
	\rho(G)\ge \sqrt m+\frac{e(T_{k,r})}{k}-\frac{D}{\sqrt m}.
	\]
	If $r=k$ or $\chi(G)\le r+1$, then for sufficiently large $m$, $V(G)$ admits a partition
	$U\cup B\cup R$ satisfying
	\[
	G[U]\cong T_{k,r},\quad N_G(b)=U\text{ for all }b\in B,
	\quad |R|=O_{\ell,r,D}(1).
	\]
\end{lemma}

\begin{proof}
	Set $c=\frac{e(T_{k,r})}{k}$. Let $H$ be the $\varepsilon$-core obtained in
Lemma~\ref{lem:pruning} with $h=e(H)$.
	By Lemmas~\ref{lem:llz-stability} and~\ref{lem:small-side},
	there are disjoint sets $U,V\subseteq V(H)$ with $d(H,K_{U,V})=o(h)$ and $1\le |U|\le k$.
Since $|U||V|=(1+o(1))h$, we have $|V|=\Theta(h)$.

If $r=k$, then $\chi(G[U])\le |U|\le r$.
It remains to consider $r<k$. In this case, the lemma's
hypothesis requires $\chi(G)\le r+1$.
At most $d(H,K_{U,V})=o(|V|)$ vertices in $V$ have a nonneighbor
in $U$. Hence some $v\in V$ is adjacent to every vertex of $U$
in $H$, and therefore also in $G$. In any proper coloring
of $G$, the color of $v$ is absent from $U$. Thus
$
\chi(G[U])+1\le\chi(G)\le r+1,
$
so $\chi(G[U])\le r$.

For $j\ge1$, adding a vertex to a smallest part of
	$T_{j,r}$ gives 
	$
	e(T_{j+1,r})-e(T_{j,r})
	=j-\big\lfloor\frac{j}{r}\big\rfloor>\frac{e(T_{j,r})}{j}.$
Thus $
	\frac{e(T_{|U|,r})}{|U|}\le\frac{e(T_{k,r})}{k} $.
By Lemmas~\ref{lem:pruning}, \ref{lem:fixed-side} and Tur\'an's theorem, we have
	\[
c-O_{\ell,r,D}(h^{-1/2})
\le \frac{e(H[U])}{|U|}
\le \frac{e(G[U])}{|U|}
\le \frac{e(T_{|U|,r})}{|U|}
\le\frac{e(T_{k,r})}{k} = c.
\]
Strict monotonicity gives $|U|=k$
for sufficiently large $h$. By integrality,
$
e(H[U])=e(G[U])=e(T_{|U|,r}).
$
Thus $H[U]=G[U]\cong T_{|U|,r}$.
		
	Since $e(H[U])>0$, Lemma~\ref{lem:core-completion}
	gives $N_H(v)=U$ for every $v\in V(H)\setminus U$.
	Applying Lemma~\ref{lem:fixed-side} to $U$ and $V(H)\setminus U$
	gives $\Phi(H)\le 1+c/\sqrt h+O_\ell(h^{-1})$.
	From the hypothesis on $\rho(G)$, we obtain
	$\Phi(G)\ge 1+c/\sqrt m-D/m$. Thus \eqref{eq:H-G} yields
	\[
	\frac{\varepsilon(m-h)}{2m}
	\le\Phi(H)-\Phi(G)
	\le c\Big(\frac1{\sqrt h}-\frac1{\sqrt m}\Big)
	+O_{\ell,r,D}(m^{-1})
	=O_{\ell,r,D}(m^{-1}). 
	\]
	Hence $m-h=O_{\ell,r,D}(1)$.
	Let $R$ consist of the endpoints outside $U$ of the edges in
	$E(G)\setminus E(H)$, and set $B=V(G)\setminus(U\cup R)$.
	Since $G$ has no isolated vertices, every vertex outside $H$
	lies in $R$. Therefore $N_G(b)=N_H(b)=U$ for every $b\in B$, and
	$|R|\le 2(m-h)=O_{\ell,r,D}(1)$.
	Counting edges gives $m=k|B|+O_{\ell,r,D}(1)$,
	so $|B|$ is sufficiently large.
\end{proof}

As in Lemma~\ref{lem:core-partition}, let $V(G)=U\cup B\cup R$ and $\rho=\rho(G)$.
Let $\bm{x}$ be a nonnegative Perron vector of $G$, normalized such that
$x_{u^*}=\max_{v\in V(G)}x_v=1.$

\begin{lemma}\label{lem:large-coordinates}
	Let $u\in U$ and $v\in V(G)\setminus U$. Then
	$x_u=1+O(\rho^{-1})
	~~\text{and}~~
	x_v=O(\rho^{-1})
	.$
\end{lemma}

\begin{proof}
By Lemma~\ref{lem:core-partition}, we have $N_G(v)\subseteq U\cup R$ for each $v\notin U$. Hence
the eigenvalue equation at $v$ gives
	\[
	\rho x_v=\sum_{w\in N_G(v)}x_w
	\le d_G(v)\le |U|+|R|=O(1).
	\]
	Thus $x_v=O(\rho^{-1})$ for every $v\in V(G)\setminus U$.
	
Since $K_{U,B}\subseteq G$, we have $\rho\ge\sqrt{|U||B|}$, which tends to infinity as $|B|$ increases.
It follows that $x_v<1$ for every $v\in V(G)\setminus U$. Hence $u^*\in U$.
For each $u\in U$, every vertex of $B$ is adjacent to $u$.
Thus
$
	\rho x_u
	=\sum_{w\in N_U(u)}x_w
	+\sum_{b\in B}x_b
	+\sum_{v\in N_R(u)}x_v.
$
	The same equation holds at $u^*$. By computation, we obtain
$$
		\rho(x_u-1)
		=\sum_{w\in N_U(u)}x_w-\sum_{w\in N_U(u^*)}x_w
	+\sum_{v\in N_R(u)}x_v-\sum_{v\in N_R(u^*)}x_v.
	$$
	
	Since $0\le x_w\le1$ for every $w\in V(G)$, we have
$|\rho(x_u-1)|\le |U|+|R|=O(1)$,
	which gives
	$x_u=1+O(\rho^{-1})$ for every $u\in U$.
\end{proof}

For a graph $G$ with a given vertex partition
$V(G)=U\cup B\cup R$ and $U\ne\varnothing$, define
\begin{equation}\label{eq:delta-definition}
	\Delta=e(G[R])+
	\sum_{v\in R}\frac{d_U(v)(|U|-d_U(v))}{|U|}.
\end{equation}

Let $G$ and $F$ be $m$-edge graphs with respective partitions
$V(G)=U\cup B_G\cup R_G$ and
$V(F)=U\cup B_F\cup R_F$
as in Lemma~\ref{lem:core-partition}.
Assume that $G[U]=F[U]$ after relabeling.    
Since $|R_G|+|R_F|=O(1)$, counting edges gives
$
m=e(G[U])+|U||B_G|+O(1)
=e(F[U])+|U||B_F|+O(1).
$
Hence $|B_G|-|B_F|=O(1)$. 
Let $\Delta_G$ and $\Delta_F$ be defined by
\eqref{eq:delta-definition}.
The following lemma converts a comparison of spectral radii
into an inequality between $\Delta_G$ and $\Delta_F$.

\begin{lemma}\label{lem:expansion}
For sufficiently large $m$,
if	$\rho(G)\ge\rho(F)$, then $\Delta_G\le\Delta_F.$
\end{lemma}
\begin{proof}
	Suppose that $\rho=\rho(G)\ge\rho(F)$. Let $\bm{x}$ be a
	nonnegative Perron vector of $G$ with $\max_v x_v=1$. Define a vector $\bm{y}$ on $V(F)$ by
	\[
	y_v=
	\begin{cases}
		x_v,&v\in U,\\[2pt]
		\displaystyle\frac1{\rho}
		\sum_{u\in N_F(v)\cap U}x_u,&v\in V(F)\setminus U.
	\end{cases}
	\]
	
By the Rayleigh principle,
$\rho\|\bm{y}\|^2-\bm{y}^{\top}A(F)\bm{y}\ge0$.
Since $y_u=x_u$ for every $u\in U$ and $G[U]=F[U]$, we have
\[
\rho\sum_{u\in U}y_u^2-2\sum_{uv\in E(F[U])}y_uy_v
=
\rho\sum_{u\in U}x_u^2-2\sum_{uv\in E(G[U])}x_ux_v.
\] 
Expanding the quadratic form gives
$
\rho\|\bm{x}\|^2-\bm{x}^{\top}A(G)\bm{x}
=\rho\sum_{w\in V(G)}x_w^2
-2\sum_{uv\in E(G)}x_ux_v.
$
For each $v\in V(G)\setminus U$, we have
$$
\rho\Big(\rho x_v^2-2x_v\sum_{u\in N_G(v)\cap U}x_u\Big)
+\Big(\sum_{u\in N_G(v)\cap U}x_u\Big)^2
=\Big(\rho x_v-\sum_{u\in N_G(v)\cap U}x_u\Big)^2
\ge0.
$$
For $w\in V(F)\setminus U$, the definition of $y_w$ gives
$
\rho y_w=\sum_{u\in N_F(w)\cap U}x_u\le |U|.
$
Thus $y_w=O(\rho^{-1})$ on $R_F$, while
Lemma~\ref{lem:large-coordinates} gives $x_v=O(\rho^{-1})$ on $R_G$.
Since $|R_G|,|R_F|=O(1)$, the total contribution from the edges
of $G[R_G]$ and $F[R_F]$ is
$O(\rho^{-1}).$
	The Rayleigh principle now gives
	\[
	\begin{aligned}
		0
		&\le 
			\rho\bigl(\rho\|\bm{y}\|^2-\bm{y}^{\top}A(F)\bm{y}\bigr)\\
		&\le (|B_G|-|B_F|)\Big(\sum_{u\in U}x_u\Big)^2
		+\sum_{v\in R_G}\Big(\sum_{u\in N_G(v)\cap U}x_u\Big)^2
		-\sum_{w\in R_F}\Big(\sum_{u\in N_F(w)\cap U}x_u\Big)^2
		+O(\rho^{-1})\\
		&=(|B_G|-|B_F|)|U|^2
		+\sum_{v\in R_G}d_U(v)^2-\sum_{w\in R_F}d_U(w)^2
		+O(\rho^{-1})\\
		&=|U|(\Delta_F-\Delta_G)+O(\rho^{-1}).
	\end{aligned}
	\]
	The last equality follows from \eqref{eq:delta-definition} and
	the edge count
	\[	
	|U|^2|B_G|+\sum_{v\in R_G}d_U(v)^2=|U|\bigl(m-e(G[U])-\Delta_G\bigr),
	\]
	with the same identity for $F$. Since $|U|(\Delta_F-\Delta_G)$ is an integer and $\rho$ is sufficiently large,
	we obtain $\Delta_G\le\Delta_F$ for sufficiently large $m$.
\end{proof}

The following elementary inequalities will be used to bound $\Delta$ from below and characterize the equality cases.

\begin{lemma}\label{lem:residues}
	Let $a\ge1$ be an integer, and let
	$t,d_1,\ldots,d_n$ be nonnegative integers with
	$d_i\le a$.
	Let $0\le s<a$ satisfy
	\(s\equiv t+\sum_{i=1}^n d_i\pmod a\).
	Then
	\[
	t+\sum_{i=1}^n\frac{d_i(a-d_i)}a
	\ge\frac{s(a-s)}a.
	\]
	Equality holds if and only if $t=0$ and at most one
	$d_i$ belongs to $\{1,\ldots,a-1\}$.
\end{lemma}

\begin{proof}
	For integers $0\le u,v\le a$, let $r=(u+v)\bmod a$.
	Then
	\begin{equation}\label{eq:subadd}
		\frac{u(a-u)}a+\frac{v(a-v)}a
		\ge\frac{r(a-r)}a.
	\end{equation}
	Indeed, the difference between the two sides is
	$\frac{2uv}{a}$ if $u+v\le a$, and
	$\frac{2(a-u)(a-v)}{a}$ otherwise.
	In particular, the inequality is strict when
	$1\le u,v\le a-1$.
	
	Let $r=t\bmod a$.
	Since $t\ge r\ge \frac{r(a-r)}{a}$,
	applying \eqref{eq:subadd} successively yields
$$
		\begin{aligned}
			t+\sum_{i=1}^n\frac{d_i(a-d_i)}a
			\ge\frac{r(a-r)}a
			+\sum_{i=1}^n\frac{d_i(a-d_i)}a
			\ge\frac{s(a-s)}a.
		\end{aligned}
$$
	If $t>0$, then $t>\frac{r(a-r)}{a}$, so the inequality is strict.
	If two of the $d_i$ belong to $\{1,\ldots,a-1\}$,
	combine them first using \eqref{eq:subadd}.
	The resulting inequality is strict and remains strict
	when the other terms are combined.
	Conversely, suppose that $t=0$ and at most one $d_i$
	belongs to $\{1,\ldots,a-1\}$.
	All other $d_i$ are $0$ or $a$ and contribute zero.
	If such a $d_i$ exists, it equals $s$; otherwise, $s=0$.
	Thus equality holds.
\end{proof}

\section{Proof of Theorem~\ref{thm:high}}

If $\ell=4$, then $\chi=3$, and the result follows from Zhai and Shu~\cite[Theorem~1.6]{ZS22}. Hence assume that $\ell\ge5$
and let $s$ be the remainder
in Definition~\ref{def:high-family}.

If $\ell=2\chi-2$, each of the $\chi-2$ vertices in the split
clique is incident with at most two edges of a cycle, and at most
one cycle edge has both endpoints outside the clique. Thus every
cycle has length at most $2(\chi-2)+1<\ell$.
If $\ell\le2\chi-3$, the split-graph side, including any extra
vertex, and the attached $K_\chi$ share just one vertex. Hence
each cycle lies on one side. Every edge on the split-graph side
meets its clique, so the cycle length is at most
$\max\{2\lfloor(\ell-1)/2\rfloor,\chi\}<\ell$.
Thus $H_{\ell,\chi}(m)$ is $C_\ell$-free.
By construction, $e(H_{\ell,\chi}(m))=m$ and $\chi(H_{\ell,\chi}(m))=\chi$.

Let $G^*$ be an $m$-edge $C_\ell$-free graph with
$\chi(G^*)\ge\chi$ whose spectral radius is maximum.
By Lemma~\ref{lem:connected}, $G^*$ is connected.
The subgraph $S_{\lfloor(\ell-1)/2\rfloor,t}$ of
$H_{\ell,\chi}(m)$ has $m-O_{\ell,\chi}(1)$ edges. So
\begin{equation}\label{eq:high-comparison-lower}
	\rho(G^*)\ge\rho(H_{\ell,\chi}(m))\ge\rho(S_{\lfloor(\ell-1)/2\rfloor,t})
	\ge\sqrt m+\frac{\lfloor(\ell-1)/2\rfloor-1}{2}
	-O_{\ell,\chi}(m^{-1/2}).
\end{equation}
We shall show that $G^*\cong H_{\ell,\chi}(m)$.
From \eqref{eq:high-comparison-lower},
Lemma~\ref{lem:core-partition} applies to $G^*$ with
$r=\lfloor(\ell-1)/2\rfloor$. Let $V(G^*)=U\cup B\cup R$
be the resulting partition, with $G^*[U]\cong K_{|U|}=K_{\lfloor(\ell-1)/2\rfloor}$.
For sufficiently large $m$, we have $|B|\ge|U|-1$.
Counting edges gives
\begin{equation}\label{eq:high-edge-count}
	m=e(G^*)=\binom{|U|}{2}+|U||B|+e(G^*[R])+
	\sum_{v\in R}d_U(v).
\end{equation}
By Definition~\ref{def:high-family} and \eqref{eq:high-edge-count}, we have $0\le s<|U|$ and
\begin{equation}\label{eq:high-remainder}
	s\equiv
	\begin{cases}
		e(G^*[R])-1+\displaystyle\sum_{v\in R}d_U(v),
		&\ell=2\chi-2,\\[5pt]
		e(G^*[R])-\binom{\chi}{2}
		+\displaystyle\sum_{v\in R}d_U(v),
		&\ell\le2\chi-3,
	\end{cases}
	\pmod{|U|}.
\end{equation}

Let $\Delta_{G^*}$ and $\Delta_H$ denote the values in
\eqref{eq:delta-definition} for the given partition of $G^*$
and the natural partition of $H_{\ell,\chi}(m)$, respectively.
Then
\begin{equation}\label{eq:high-candidate-cost}
	\Delta_H=
	\begin{cases}
		1+\dfrac{s(|U|-s)}{|U|},&\ell=2\chi-2,\\[5pt]
		\displaystyle\binom{\chi}{2}-\frac{\chi-1}{|U|}
		+\frac{s(|U|-s)}{|U|},&\ell\le2\chi-3.
	\end{cases}
\end{equation}

\begin{lemma}\label{lem:high-small-cost}
	If $\ell=2\chi-2$, then $\Delta_{G^*}\ge\Delta_H$,
	with equality if and only if $G^*\cong H_{\ell,\chi}(m)$.
\end{lemma}

\begin{proof}
	
We have $|U|=\lfloor(\ell-1)/2\rfloor=\chi-2$.
If $e(G^*[R])=0$, then $G^*-U$ is independent. Coloring $U$ with
$|U|$ distinct colors and $B\cup R$ with one new color gives
$\chi(G^*)\le |U|+1=\chi-1$, contradicting $\chi(G^*)\ge\chi$.
Hence $e(G^*[R])\ge1$.
	By \eqref{eq:high-remainder}, we apply
	Lemma~\ref{lem:residues} with $a=|U|$,
	$t=e(G^*[R])-1\ge0$, and the degrees $d_U(v)$,
	$v\in R$, as the values $d_i$. This gives
	\[
	\begin{aligned}
		\Delta_{G^*}
		=1+\bigl(e(G^*[R])-1\bigr)
		+\sum_{v\in R}\frac{d_U(v)(|U|-d_U(v))}{|U|}
	\ge1+\frac{s(|U|-s)}{|U|}
		=\Delta_H.
	\end{aligned}
	\]
		By \eqref{eq:high-comparison-lower} and Lemma~\ref{lem:expansion},
		we have $\Delta_{G^*}\le\Delta_H$. Together with the lower bound
		above, this yields $\Delta_{G^*}=\Delta_H$.
		The equality condition in Lemma~\ref{lem:residues} shows that
		$G^*[R]$ has a unique edge $xy$, and at most one vertex
		$v\in R$ satisfies $0<d_U(v)<|U|$.
	If $d_U(x)<|U|$, color $U$ with $|U|$ distinct colors,
	give $x$ the color of a nonneighbor in $U$, and give
	all other vertices outside $U$ one new color.
	This yields $\chi(G^*)\le|U|+1<\chi$, a contradiction.
	Thus $N_U(x)=U$, and similarly $N_U(y)=U$.
	
	Every vertex outside $U\cup\{x,y\}$ has neighbors only
	in $U$, and none is isolated.
	Include those with neighborhood $U$ in $B$.
	By \eqref{eq:high-edge-count}, the extra vertex exists precisely when $s>0$ and has degree $s$.
	Hence $G^*\cong H_{\ell,\chi}(m)$.
	Conversely, if $G^*\cong H_{\ell,\chi}(m)$, then
	$
	\Delta_{G^*}=1+\frac{s(|U|-s)}{|U|}=\Delta_H.
	$
\end{proof}

For Lemmas~\ref{lem:high-critical-clique}--\ref{lem:high-clique-cost},
assume $\ell\le2\chi-3$.
Choose an induced subgraph $Q$ of $G^*$ of minimum order with
$\chi(Q)\ge\chi$. Then $\chi(Q)=\chi$ and
$\delta(Q)\ge\chi-1$.
Since $d_{G^*}(b)=|U|<\chi-1$ for every $b\in B$,
the minimum-degree condition implies
$V(Q)\cap B=\varnothing$.
Hence $V(Q)\subseteq U\cup R$, and in particular,
$V(Q)\setminus U\subseteq R$.

\begin{lemma}\label{lem:high-critical-clique}
	If $\Delta_{G^*}\le\Delta_H$, then $Q\cong K_\chi$ and
	$V(Q)\cap U=\{u_0\}$ for some $u_0\in U$. Moreover,
	$N_U(v)=\{u_0\}$ for every $v\in V(Q)\setminus\{u_0\}$.
\end{lemma}

\begin{proof}
	Suppose that $e(G^*[R])\ge\binom{\chi}{2}$. Applying
	Lemma~\ref{lem:residues} with modulus $|U|$ to
	$e(G^*[R])-\binom{\chi}{2}$ and the degrees $d_U(v)$ for $v\in R$,
	we obtain from \eqref{eq:high-remainder} and
	\eqref{eq:high-candidate-cost} that
	\[
	\Delta_{G^*}
	\ge \binom{\chi}{2}+\frac{s(|U|-s)}{|U|}
	=\Delta_H+\frac{\chi-1}{|U|}>\Delta_H,
	\]
	a contradiction. Hence $e(G^*[R])<\binom{\chi}{2}$.
	Since $e(Q)\ge\binom{\chi}{2}$ and $V(Q)\subseteq U\cup R$,
	we have $V(Q)\cap U\ne\varnothing$.
	
	The graph $Q-U$ is connected. Otherwise, each component
	of $Q-U$ together with $V(Q)\cap U$ induces a proper
	subgraph of $Q$ and is therefore $(\chi-1)$-colorable.
	Since $V(Q)\cap U$ is a clique, these colorings can be
	permuted to agree on it, giving a $(\chi-1)$-coloring of $Q$,
	a contradiction.
	
Since $G^*[U\cup B]$ is a complete split graph with clique
$U$ and $|B|\ge |U|-1$, any two distinct vertices $u,u'\in U$
are joined there by a path of every length from $1$ to $2|U|-2$.
Let $v_0\cdots v_L$ be a path in $G^*[R]$ with
$uv_0,u'v_L\in E(G^*)$ for distinct $u,u'\in U$.
If
\begin{equation}\label{eq:high-forbidden-paths}
	\ell-2|U|\le L\le\ell-3,
\end{equation}
then $1\le\ell-L-2\le2|U|-2$. We can choose a path of length $\ell-L-2$ from
$u'$ to $u$ in $G^*[U\cup B]$, say
$u'=w_0,w_1,\ldots,w_{\ell-L-2}=u$.
The sequence
$
u\,v_0\,v_1\,\cdots\,v_L\,w_0\,w_1\,\cdots\,w_{\ell-L-2}
$
forms a cycle of length $\ell$,
a contradiction.
	
Let $Z$ be the set of vertices of $Q-U$ with no neighbor in $U$.
Each vertex of $Z$ has all its $Q$-neighbors in $R$. If
$|Z|\ge\chi-1$, then counting the edges incident with any
$\chi-1$ vertices of $Z$ gives
$
e(G^*[R])\ge(\chi-1)^2-\binom{\chi-1}{2}=\binom{\chi}{2},
$
a contradiction. Thus $|Z|\le\chi-2$. Since $\delta(Q)\ge\chi-1$,
every vertex of $Z$ has at least two neighbors in $V(Q)\setminus(U\cup Z)$.
Suppose, to the contrary, that there are distinct vertices
$v,w\in V(Q)\setminus U$ with $uv,u'w\in E(G^*)$ for some
distinct vertices $u,u'\in U$. Choose such a pair $v,w$ at
minimum distance in $Q-U$, and let $P$ be a shortest
$v,w$-path of length $L$.

Suppose that $L=1$, so $P=vw$. If $\ell=2|U|+1$, the edge
$vw$ is forbidden by \eqref{eq:high-forbidden-paths}.
Thus $\ell=2|U|+2$, and \eqref{eq:high-forbidden-paths}
forbids paths of lengths two and three whose endpoints
have distinct neighbors in $U$. In particular, $v$ and $w$
have no common neighbor in $Q-U$.
If $w$ has a neighbor $y\in Z$, choose a neighbor $z$ of $y$
in $Q-U$ outside $Z\cup\{w\}$. Since $v$ and $w$ have no
common neighbor, $z\ne v$. The path $wyz$ forces
$N_U(z)=\{u'\}$, so $vwyz$ is forbidden. Thus $w$ has no
neighbor in $Z$, and the same holds for $v$ by symmetry.

Since $\ell=2|U|+2\le2\chi-3$, we have $\chi\ge |U|+3$.
By $\delta(Q)\ge\chi-1$, each of $v,w$ has at least
$\chi-1-|U|\ge2$ neighbors in $Q-U$. Choose
$x\in N_{Q-U}(v)\setminus\{w\}$ and
$y\in N_{Q-U}(w)\setminus\{v\}$. Both lie outside $Z$,
and they are distinct. The paths $xvw$ and $vwy$ force
$N_U(x)=\{u'\}$ and $N_U(y)=\{u\}$. Hence $xvwy$ is
forbidden, a contradiction. Therefore $L\ge2$.

By the minimality of $L$, all $L-1$ internal vertices of $P$
lie in $Z$. Then \eqref{eq:high-forbidden-paths}
gives the lower bound in
$
\ell-2\le L\le |Z|+1\le\chi-1\le\ell-2.
$
$L=\chi-1=\ell-2$. A common neighbor of the endpoints of $P$ in $U$ would
close $P$ into a $C_\ell$. Thus their
neighborhoods in $U$ are disjoint, and at most $|U|$ edges
join $V(P)$ to $U$.
The path $P$ has $\chi$ vertices and is induced, so summing
their degrees in $Q$ counts exactly $\chi-1$ edges twice.
Using $\delta(Q)\ge\chi-1$ and $|U|\le\chi-2$, we obtain
\[
e(G^*[R])
\ge \chi(\chi-1)-|U|-(\chi-1)
= (\chi-1)^2-|U|
\ge \binom{\chi}{2},
\]
a contradiction. Hence, for distinct $v,w\in V(Q)\setminus U$,
any $u\in N_U(v)$ and $u'\in N_U(w)$ satisfy $u=u'$.
	
	Choose $u_0\in V(Q)\cap U$. Since $V(Q)\cap U$ is a clique,
	\[
	|N_Q(u_0)\setminus U|
	=d_Q(u_0)-\bigl(|V(Q)\cap U|-1\bigr)
	\ge\chi-|V(Q)\cap U|\ge2.
	\]
	For any $v\in V(Q)\setminus U$, choose
	$w\in N_Q(u_0)\setminus(U\cup\{v\})$.
	The preceding conclusion gives $N_U(v)\subseteq\{u_0\}$.
	Any other vertex of $V(Q)\cap U$ would therefore have
	degree at most $|V(Q)\cap U|-1<\chi-1$ in $Q$.
	Thus $V(Q)\cap U=\{u_0\}$.
	
	Each neighbor of $u_0$ in $Q$ has exactly one neighbor in $U$.
	Since $\delta(Q)\ge\chi-1$ and $|U|\ge2$, we have
	\[
	\begin{aligned}
		\Delta_{G^*}
		&\ge e(Q-u_0)+\frac{|U|-1}{|U|}d_Q(u_0)
		=e(Q)-\frac{d_Q(u_0)}{|U|}\\
		&\ge \frac{\chi-1}{2}\Big(|V(Q)|-\frac{2}{|U|}\Big).
	\end{aligned}
	\]
	The last inequality follows from the degree sum in $Q$,
	since the coefficient of $d_Q(u_0)$ is
	$1/2-1/|U|\ge0$. Combining this bound with
	$\Delta_{G^*}\le\Delta_H$ and \eqref{eq:high-candidate-cost},
	we obtain
	\[
	\frac{\chi-1}{2}\bigl(|V(Q)|-\chi\bigr)
	\le\frac{s(|U|-s)}{|U|}\le\frac{|U|}{4}<\frac{\chi-1}{2}.
	\]
	Hence $|V(Q)|=\chi$. Since $\delta(Q)\ge\chi-1$, we have
	$Q\cong K_\chi$. Every vertex of $Q-u_0$ is therefore
	adjacent to $u_0$ and has neighborhood $\{u_0\}$ in $U$.
\end{proof}

\begin{lemma}\label{lem:high-clique-cost}
We have $\Delta_{G^*}\ge\Delta_H$.
	Equality holds if and only if $G^*\cong H_{\ell,\chi}(m)$.
\end{lemma}
\begin{proof}
	It suffices to consider $\Delta_{G^*}\le\Delta_H$.
By Lemma~\ref{lem:high-critical-clique},
$Q-u_0\cong K_{\chi-1}\subseteq G^*[R]$
and $d_U(v)=1$ for every $v\in V(Q)\setminus\{u_0\}$.
Set $t_0=e(G^*[R])-\binom{\chi-1}{2}\ge0$.
By \eqref{eq:high-remainder}, we obtain
$
s\equiv t_0+\sum_{v\in R\setminus V(Q)}d_U(v)
\pmod{|U|}.
$
	Thus Lemma~\ref{lem:residues} gives
	\[
	\begin{aligned}
		\Delta_{G^*}
		&=\binom{\chi}{2}-\frac{\chi-1}{|U|}
		+t_0+\sum_{v\in R\setminus V(Q)}
		\frac{d_U(v)(|U|-d_U(v))}{|U|}\\
		&\ge\binom{\chi}{2}-\frac{\chi-1}{|U|}
		+\frac{s(|U|-s)}{|U|}
		=\Delta_H.
	\end{aligned}
	\]
	Thus $\Delta_{G^*}=\Delta_H$.
	By the equality condition in Lemma~\ref{lem:residues},
	we have $t_0=0$, and at most one vertex
	$v\in R\setminus V(Q)$ satisfies $0<d_U(v)<|U|$.
	Since $Q-u_0\subseteq G^*[R]$, we obtain
 $E(G^*[R])=E(Q-u_0)$. Every vertex of
	$R\setminus V(Q)$ has neighbors only in $U$.
	Since $G^*$ has no isolated vertices, the equality condition implies
	that all have neighborhood $U$, except for a unique
	vertex $z$ of degree $s$ when $s>0$.
	
Suppose that $s>0$ and $u_0\notin N_U(z)$, and choose
$u\in N_U(z)$. Let $\bm{x}$ be a positive Perron vector of $G^*$.
If $x_{u_0}\ge x_u$, replace $zu$ by $zu_0$.
If $x_u>x_{u_0}$, replace $u_0w$ by $uw$ for every
$w\in V(Q)\setminus\{u_0\}$. In the latter case, the copy of
$K_\chi$ meets $U$ at $u$, which is adjacent to $z$.
In either case, the resulting graph is isomorphic to
$H_{\ell,\chi}(m)$ and has larger spectral radius by
Lemma~\ref{lem:edge-moving}, contradicting the choice of $G^*$.
Hence $u_0\in N_U(z)$ whenever $s>0$, and
$G^*\cong H_{\ell,\chi}(m)$.
	Conversely, this isomorphism gives
	$\Delta_{G^*}=\Delta_H$ by \eqref{eq:high-candidate-cost}.
	This completes the proof.
\end{proof}

	\begin{proof}[\bf{Proof of Theorem~\ref{thm:high}}]
	After relabeling the vertices, $G^*$ and $H_{\ell,\chi}(m)$ have the same
		clique core. By \eqref{eq:high-comparison-lower}
		and Lemma~\ref{lem:expansion}, $\Delta_{G^*}\le\Delta_H$.
		If $\ell=2\chi-2$, Lemma~\ref{lem:high-small-cost}
		implies $G^*\cong H_{\ell,\chi}(m)$.
		If $\ell\le2\chi-3$, Lemma~\ref{lem:high-clique-cost}
		gives $\Delta_{G^*}=\Delta_H$, and its equality
		characterization yields $G^*\cong H_{\ell,\chi}(m)$.
		Since $G^*$ was an arbitrary graph attaining the maximum
		spectral radius, the bound and its equality
		characterization follow.
	\end{proof}

\section{Proof of Theorem~\ref{thm:low}--\ref{cor:unrestricted-cycles}}

Throughout this section, let $\ell\ge5$ and
$3\le\chi\le\lfloor(\ell+1)/2\rfloor$, and let $T,t,s$ be
as in Definition~\ref{def:low-family}.
Any graph containing $T$ as an induced subgraph and whose
remaining vertices form an independent set can be colored
with $\chi-1$ colors on $T$ and one additional color outside
$T$. Along any cycle, each vertex outside $T$ is followed
by a vertex of $T$, so the cycle has length at most
$2|V(T)|<\ell$.
For sufficiently large $m$, we have $t\ge1$. In
$T_{\ell,\chi}(m)$, one vertex of $\overline K_t$ together
with one vertex from each part of $T$ forms a $K_\chi$.
Thus $\chi(T_{\ell,\chi}(m))=\chi$.

Let $G^*$ be an $m$-edge $C_\ell$-free graph with
$\chi(G^*)\le\chi$ whose spectral radius is maximum.
Let $\bm y$ be the unit Perron vector of $K_{|V(T)|,t}$,
extended by zero to the additional vertex when $s>0$.
Thus \(y_v = 1/\sqrt{2|V(T)|}\) on \(V(T)\), \(y_v = 1/\sqrt{2t}\) on \(V(\overline K_t)\), and \(y_z=0\) when \(s>0\).
Since $\|\bm y\|=1$, the Rayleigh principle gives
\begin{equation}\label{eq:low-comparison-lower}
	\begin{aligned}
		\rho(G^*)
		\ge\rho(T_{\ell,\chi}(m))
		\ge\bm y^\top A(T_{\ell,\chi}(m))\bm y
		=\sqrt m+\frac{e(T)}{|V(T)|}
		-O_{\ell,\chi}(m^{-1/2}),
	\end{aligned}
\end{equation}
where $m=e(T)+|V(T)|t+s$.
Lemma~\ref{lem:core-partition} applies to $G^*$ with $r=\chi-1$. Let $V(G^*)=U\cup B\cup R$ be the resulting partition with $G^*[U]\cong T$. For convenience, we identify $T$ with $G^*[U]$.

By Lemma \ref{lem:connected}, \(G^*\) is connected. Let $\bm{x}$ be a positive Perron vector of $G^*$ normalized by
$\max_v x_v=1$, and write $\rho=\rho(G^*)$.

\begin{lemma}\label{lem:optimal-neighborhood}
	Suppose that $G^*$ is obtained from $T\vee\overline K_t$
	by adding a vertex $z$ with $N_{G^*}(z)\subseteq V(T)$
	and $d_{G^*}(z)=s>0$.
	Then $G^*\cong T_{\ell,\chi}(m)$.
\end{lemma}

\begin{proof}
Let $V_1,\ldots,V_{\chi-1}$ be the parts of $T$, and set
$s_i=|N_{G^*}(z)\cap V_i|$.
Both modifications below preserve the edge count, keep the vertices outside $U$ independent, and leave the induced subgraph on $U$ isomorphic to $T$. Hence both modified graphs are $C_\ell$-free and have chromatic number at most $\chi$. 

First, suppose that $|V_i|<|V_j|$ and $s_j>0$.
Suppose, to the contrary, that $s_i<|V_i|$.
Choose $u\in V_i\setminus N_{G^*}(z)$ and
$v\in V_j\cap N_{G^*}(z)$.
	Subtracting the eigenvalue equations at $u$ and $v$ and
	using Lemma~\ref{lem:large-coordinates}, we obtain
	\[
	\rho(x_u-x_v)
	=\sum_{w\in V_j}x_w-\sum_{w\in V_i}x_w-x_z
	=|V_j|-|V_i|+O_{\ell,\chi}(\rho^{-1})>0
	\]
	for sufficiently large $m$.
	By Lemma~\ref{lem:edge-moving}, replacing $zv$ by $zu$
	strictly increases the spectral radius, contradicting
	the choice of $G^*$.
	Hence, if $|V_i|<|V_j|$ and $s_j>0$, then $s_i=|V_i|$.
	Thus all vertices in smaller parts are selected before
	any vertex in larger parts.
	
 Next, suppose that $|V_i|=|V_j|=b$ and $d=s_j-s_i\ge2$.
Choose $u\in V_i\setminus N_{G^*}(z)$ and
$v\in V_j\cap N_{G^*}(z)$.
Let $S_i=\sum_{w\in V_i}x_w$ and
$S_j=\sum_{w\in V_j}x_w$.
For $k\in\{i,j\}$ and $w\in V_k$, the eigenvalue equation gives
\[
\rho x_w
=\sum_{q\in U\setminus V_k}x_q
+\sum_{q\in V(\overline K_t)}x_q
+\bigl(A(G^*)\bigr)_{wz}x_z,\]
where the last term equals $x_z$ if $wz\in E(G^*)$
and $0$ otherwise.
Summing over $w\in V_k$ and using $|V_k|=b$, we obtain
\[
\rho S_k
=b\Big(
\sum_{q\in U}x_q-S_k
+\sum_{q\in V(\overline K_t)}x_q
\Big)+s_kx_z.
\]
Subtracting the equation for $V_i$ from that for $V_j$ gives $(\rho+b)(S_j-S_i)=d x_z$.
Since $K_{b,b}\subseteq G^*$, we have $\rho\ge b$.
Using $2\le d\le b$ and the eigenvalue equations at $u,v$, we obtain
\[
0<x_v-x_u
=\frac{x_z-(S_j-S_i)}{\rho}
<\frac{x_z}{\rho}
\le\frac{2x_z}{\rho+b}
\le S_j-S_i.
\]
		
Let $G'$ be the graph obtained from $G^*$ by replacing
the parts $V_i,V_j$ of $G^*[U]$ with
$V_i'=(V_i\setminus\{u\})\cup\{v\}$ and
$V_j'=(V_j\setminus\{v\})\cup\{u\}$, respectively,
keeping all edges with an endpoint outside $U$ unchanged.
Then $|N_{G'}(z)\cap V_i'|=s_i+1$ and
$|N_{G'}(z)\cap V_j'|=s_j-1$.  It follows that
	\[
	\bm{x}^{\top}\bigl(A(G')-A(G^*)\bigr)\bm{x}
	=2(x_v-x_u)\bigl((S_j-x_v)-(S_i-x_u)\bigr)>0.
	\]
	The Rayleigh principle gives $\rho(G')>\rho(G^*)$,
	a contradiction.
	Hence $|s_i-s_j|\le1$ whenever $|V_i|=|V_j|$.
	Thus the neighbors of $z$ are chosen as prescribed in
	Definition~\ref{def:low-family}, so $G^*\cong T_{\ell,\chi}(m)$.
	This proves the lemma.
\end{proof}

\begin{proof}[\bf{Proof of Theorem~\ref{thm:low}}]
	After relabeling, both $G^*$ and $T_{\ell,\chi}(m)$ have core $T$.
	By \eqref{eq:low-comparison-lower}, Lemma~\ref{lem:expansion},
	and \eqref{eq:delta-definition},
$\Delta_{G^*}\le\Delta_{T_{\ell,\chi}(m)}
	=\frac{s(|U|-s)}{|U|}.$
	Counting the edges of $G^*$ gives
	\[
	m-e(T)=|U||B|+e(G^*[R])+\sum_{v\in R}d_U(v).
	\]
	By Definition~\ref{def:low-family},
	$s\equiv e(G^*[R])+\sum_{v\in R}d_U(v)\pmod{|U|}$.
	Applying Lemma~\ref{lem:residues} to $e(G^*[R])$
	and the degrees $d_U(v)$, $v\in R$, yields
	\[
	\Delta_{G^*}
	=e(G^*[R])+\sum_{v\in R}\frac{d_U(v)(|U|-d_U(v))}{|U|}
	\ge\frac{s(|U|-s)}{|U|}.
	\]
	Hence equality holds. By the equality condition in
	Lemma~\ref{lem:residues}, $e(G^*[R])=0$, and at most one
	vertex of $R$ has degree into $U$ strictly between $0$ and $|U|$.
Since $e(G^*[R])=0$, the vertices outside $U$ form an
independent set. As $G^*$ has no isolated vertices, the
equality condition and the congruence for $s$ imply that every
vertex outside $U$ has neighborhood $U$, except for one
vertex $z$ of degree $s$ when $s>0$. The edge count shows that
exactly $(m-e(T)-s)/|U|=t$ vertices outside $U$ have
neighborhood $U$.

If $s=0$, this gives $G^*\cong T_{\ell,\chi}(m)$.
If $s>0$, then $G^*-z\cong T\vee\overline K_t$ and
$N_{G^*}(z)\subseteq U$, so Lemma~\ref{lem:optimal-neighborhood}
gives the same conclusion. Since $G^*$ was an arbitrary
graph attaining the maximum spectral radius, this proves
both the bound and the equality case.
\end{proof}

\begin{proof}[\bf{Proof of Theorem~\ref{cor:unrestricted-cycles}}]
	Let $\chi_0=\lfloor(\ell+1)/2\rfloor$.
 $H_{\ell,\chi_0+1}(m)$ and
	$T_{\ell,\chi_0}(m)$ have the same clique core on $U$,
	where $|U|=\lfloor(\ell-1)/2\rfloor=\chi_0-1$.
	Let $s$ be the remainder in the definition of $T_{\ell,\chi_0}(m)$.
	Consider the natural partition $U\cup B\cup R$ of
	$H_{\ell,\chi_0+1}(m)$. Counting edges gives
	\[
	s\equiv m-\binom{|U|}{2}
	\equiv e(H_{\ell,\chi_0+1}(m)[R])+\sum_{v\in R}d_U(v)
	\pmod{|U|}.
	\]
	Since $H_{\ell,\chi_0+1}(m)$ has an edge with both endpoints outside $U$ and
	every vertex of $B$ has neighborhood $U$, we have
	$e(H_{\ell,\chi_0+1}(m)[R])>0$.
	Thus equality in Lemma~\ref{lem:residues} cannot hold.
 Hence
$
\Delta_{H_{\ell,\chi_0+1}(m)}
>\Delta_{T_{\ell,\chi_0}(m)}.
$
	By Lemma~\ref{lem:expansion}, this implies
	$
	h_{\ell,\chi_0+1}(m)<t_{\ell,\chi_0}(m)
$
	for sufficiently large $m$.
	Let $G$ be an $m$-edge $C_\ell$-free graph without
	isolated vertices.
	If $\chi(G)\le\chi_0$, Theorem~\ref{thm:low} gives
	$
	\rho(G)\le t_{\ell,\chi_0}(m),
	$
	with equality if and only if $G\cong T_{\ell,\chi_0}(m)$.
	Otherwise, $\chi(G)\ge\chi_0+1$, and
	Theorem~\ref{thm:high} gives
	\[
	\rho(G)\le h_{\ell,\chi_0+1}(m)<t_{\ell,\chi_0}(m).
	\]
	This completes the proof.
\end{proof}

\section{Further questions}\label{sec:further-questions}

For all sufficiently large $m$, Theorems~\ref{thm:high}
and~\ref{thm:low} determine the maximum spectral radius
and the extremal graphs for each prescribed chromatic
number $3\le\chi\le\ell-1$. When $\chi\ge\ell$, attaching
a copy of $K_\chi$ as in Theorem~\ref{thm:high} creates a
copy of $C_\ell$. This leads to the following problem.

\begin{problem}\label{prob:high-chromatic-cycles}
	Let $\ell\ge4$ and $\chi\ge\ell$ be fixed integers.
	For all sufficiently large $m$, determine
	\[
	\max\bigl\{\rho(G): e(G)=m,\ G\text{ is }C_\ell\text{-free},\
	\chi(G)\ge\chi\bigr\},
	\]
	and characterize all extremal graphs.
\end{problem}

\begin{theorem}[Erd\H{o}s~\cite{Erdos59}]
	For every pair of integers $g\ge3$ and $r\ge2$, there exists
	a graph with girth greater than $g$ and chromatic number
	at least $r$.
\end{theorem}

Apply the theorem with $g=\ell$ and $r=\chi$. The graph
it gives has a component $H$ with $\chi(H)\ge\chi$.
For each $m\ge e(H)$, we add $m-e(H)$ leaves to one
vertex of $H$. This gives an $m$-edge $C_\ell$-free graph
with chromatic number at least $\chi$, since adding leaves
creates no new cycles and preserves the chromatic number.
Thus the class in Problem~\ref{prob:high-chromatic-cycles}
is nonempty for all sufficiently large $m$.

\section{Acknowledgments}
The corresponding author was supported by the National Natural Science Foundation of China (No. 12471331).
In the early stage of this work, large language models helped us think about proof ideas. We used their outputs only for inspiration. The authors are responsible for all content in the final paper. This article is theoretical and uses no datasets.


\begin{thebibliography}{99}
	\bibitem{AHL02}
	N. Alon, S. Hoory, N. Linial,
	The Moore bound for irregular graphs,
	Graphs Combin. 18 (2002), no. 1, 53--57.
	
	
	
	
\bibitem{BS74}
J.~A. Bondy, M. Simonovits,
Cycles of even length in graphs,
J. Combin. Theory Ser. B 16 (1974), 97--105.	
	
	
	\bibitem{BH85}
	R. A. Brualdi, A. J. Hoffman,
	On the spectral radius of $(0,1)$-matrices,
	Linear Algebra Appl. 65 (1985), 133--146.
	


\bibitem{CJ02}
L. Caccetta, R.-Z. Jia,
Edge maximal non-bipartite graphs without odd cycles of prescribed lengths,
Graphs Combin. 18 (2002), no. 1, 75--92.

\bibitem{Erdos71}
P. Erd\H{o}s,
Some unsolved problems in graph theory and combinatorial analysis,
in: Combinatorial Mathematics and its Applications
(Proc. Conf., Oxford, 1969),
Academic Press, London, 1971, pp. 97--109.

\bibitem{Erdos59}
P. Erd\H{o}s, Graph theory and probability,
Canad. J. Math. 11 (1959), 34--38.
	
	\bibitem{EG59}
P. Erd\H{o}s, T. Gallai,
		On maximal paths and circuits of graphs,
		Acta Math. Acad. Sci. Hungar. 10 (1959), 337--356.
		
		
			
		\bibitem{ES66}
		P. Erd\H{o}s, M. Simonovits,
		A limit theorem in graph theory,
		Studia Sci. Math. Hungar. 1 (1966), 51--57.
		
		\bibitem{ES46}
		P. Erd\H{o}s, A.~H. Stone,
		On the structure of linear graphs,
		Bull. Amer. Math. Soc. 52 (1946), 1087--1091.
	
	\bibitem{FKV16}
	Z. F\"uredi, A. V. Kostochka, J. Verstra\"ete,
	Stability in the Erd\H{o}s--Gallai theorems on cycles and paths,
	J. Combin. Theory Ser. B 121 (2016), 197--228.
	
	\bibitem{FLZ}
	L. Fang, H. Lin, M. Zhai,
	Edge-spectral supersaturation for tripartite color-critical graphs,
	arXiv:2608.04485v2 (2026).
	
	
	
	\bibitem{FG15}
	Z. F\"uredi, D. S. Gunderson,
	Extremal numbers for odd cycles,
	Combin. Probab. Comput. 24 (2015), no. 4, 641--645.
	
	
	\bibitem{LY24}
	S. Li, Y. Yu,
	Spectral extrema of graphs with fixed size:
	Forbidden triangles and pentagons,
	Discrete Math. 347 (2024), no. 11, Paper No. 114151, 18 pp.
	
	\bibitem{LZS}
	X. Li, M. Zhai, J. Shu,
	A Brualdi--Hoffman--Tur\'an problem on cycles,
	European J. Combin. 120 (2024), Paper No. 103966, 13 pp.
	
	\bibitem{LFP24}
	Y. Li, L. Feng, Y. Peng,
	A spectral extremal problem on non-bipartite triangle-free graphs,
	Electron. J. Combin. 31 (2024), no. 1, Paper No. 1.52, 29 pp.
	
	\bibitem{LLZ}
	Y. Li, H. Liu, S. Zhang,
	An edge-spectral Erd\H{o}s--Stone--Simonovits theorem
	and its stability,
	arXiv:2508.15271v2 (2026).
	
	\bibitem{LLZcritical}
	Y. Li, H. Liu, S. Zhang,
	Edge-spectral Tur\'an theorems for color-critical graphs
	with applications, arXiv:2511.15431v3 (2026).
	
	\bibitem{LP22}
	Y. Li, Y. Peng,
	The maximum spectral radius of non-bipartite graphs
	forbidding short odd cycles,
	Electron. J. Combin. 29 (2022), no. 4, Paper No. 4.2, 27 pp.
	
	
	\bibitem{LNW21}
	H. Lin, B. Ning, B. Wu,
	Eigenvalues and triangles in graphs,
	Combin. Probab. Comput. 30 (2021), no. 2, 258--270.
	
	\bibitem{LLLY}
	C. Liu, J. Li, S. Li, Y. Yu,
	A Brualdi--Hoffman--Tur\'an problem on theta graph,
	Adv. Appl. Math. 173 (2026), Part B, Paper No. 103000, 40 pp.
	
	\bibitem{LLH24}
	Z. Lou, L. Lu, X. Huang,
	Spectral radius of graphs with given size and odd girth,
	Electron. J. Combin. 31 (2024), no. 1, Paper No. 1.58, 18 pp.
	
	\bibitem{LLZ25}
	Z. Lou, L. Lu, M. Zhai,
	A refinement on spectral Mantel's theorem,
	European J. Combin. 127 (2025), Paper No. 104142, 14 pp.
	
	\bibitem{MLH}
	G. Min, Z. Lou, Q. Huang,
	A sharp upper bound on the spectral radius of
	$C_5$-free/$C_6$-free graphs with given size,
	Linear Algebra Appl. 640 (2022), 162--178.
	
	\bibitem{N02}
	V. Nikiforov,
	Some inequalities for the largest eigenvalue of a graph,
	Combin. Probab. Comput. 11 (2002), no. 2, 179--189.
	
	
	\bibitem{N06walks}
	V.~Nikiforov,
	Walks and the spectral radius of graphs,
	Linear Algebra Appl. 418 (2006), no. 1, 257--268.
	
	\bibitem{N09}
	V. Nikiforov,
	The maximum spectral radius of $C_4$-free graphs
	of given order and size,
	Linear Algebra Appl. 430 (2009), no. 11-12, 2898--2905.
	
	\bibitem{Nosal70}
	E. Nosal,
	Eigenvalues of Graphs,
	Master's thesis, University of Calgary, 1970.
	
	\bibitem{RWWY}
	S. Ren, J. Wang, S. Wang, W. Yang,
	Extremal triangle-free graphs with chromatic number at least four,
	arXiv:2404.07486v2 (2025).
	
	
	\bibitem{Simonovits68}
	M. Simonovits,
	A method for solving extremal problems in graph theory,
	stability problems,
	in: Theory of Graphs (Proc. Colloq., Tihany, 1966),
	Academic Press, New York, 1968, pp. 279--319.
	
	
	\bibitem{Simonovits74}
	M. Simonovits,
	Extremal graph problems with symmetrical extremal graphs.
	Additional chromatic conditions,
	Discrete Math. 7 (1974), 349--376.
	
	
	\bibitem{SL23}
	W. Sun, S. Li,
	The maximum spectral radius of $\{C_3,C_5\}$-free graphs
	of given size,
	Discrete Math. 346 (2023), no. 7, Paper No. 113440, 13 pp.
	\bibitem{SV08}
	B. Sudakov, J. Verstra\"ete,
	Cycle lengths in sparse graphs,
	Combinatorica 28 (2008), no. 3, 357--372.
	
	\bibitem{Turan41}
	P. Tur\'an,
	On an extremal problem in graph theory (in Hungarian),
	Mat. Fiz. Lapok 48 (1941), 436--452.
	
	\bibitem{WXH}
	B. Wu, E. Xiao, Y. Hong,
	The spectral radius of trees on $k$ pendant vertices,
	Linear Algebra Appl. 395 (2005), 343--349.
	
	\bibitem{YP25}
	X. Yuan, Y. Peng,
	Tight bound on the minimum degree to guarantee graphs forbidding
	some odd cycles to be bipartite,
	European J. Combin. 127 (2025), Paper No. 104143.
	
	
	\bibitem{ZLS}
	M. Zhai, H. Lin, J. Shu,
	Spectral extrema of graphs with fixed size:
	Cycles and complete bipartite graphs,
	European J. Combin. 95 (2021), Paper No. 103322, 18 pp.
	
	\bibitem{ZS22}
	M. Zhai, J. Shu,
	A spectral version of Mantel's theorem,
	Discrete Math. 345 (2022), no. 1, Paper No. 112630, 10 pp.
	
	
\bibitem{ZouLP}
L. Zou, Y. Li, Y. Peng,
Strong spectral stabilities for $C_{2k+1}$-free graphs,
arXiv:2508.13643v2 (2025).
	
	

\end{thebibliography}
\end{document}